\documentclass[10pt]{amsart}
\usepackage{amsthm}
\usepackage{amssymb}
\usepackage{amsmath}
\usepackage{mathtools}
\usepackage{pdfpages}
\usepackage{float}
\usepackage[colorlinks=true,pdftex,unicode=true,linktocpage,bookmarksopen,hypertexnames=false]{hyperref}
\usepackage{tikz-cd}
\usepackage{caption}
\usepackage[capitalise]{cleveref}
\usepackage{physics}
\usepackage{quiver}
\usepackage{MnSymbol}
\usepackage{graphicx}
\usepackage{relsize}

\usepackage{xcolor}
\DeclareRobustCommand{\GPTadd}[1]{{\color{red}\hypersetup{allcolors=red}#1}}
\DeclareRobustCommand{\GPTremove}[1]{{\color{green!50!black}\hypersetup{allcolors=green!50!black}#1}}

\newcommand{\Hom}{\mathsf{Hom}}
\newcommand{\End}{\operatorname{End}}

\newcommand{\Ext}{\operatorname{Ext}}

\newcommand{\Se}{S}

\newcommand{\E}{E}

\newcommand{\Tot}{\operatorname{Tot}}

\newcommand{\br}{\mathrm{b}}
\newcommand{\ab}{\mathrm{ab}}
\newcommand{\Ab}{\mathrm{Ab}}

\newcommand{\Z}{\mathbb{Z}}
\newcommand{\QQ}{\mathbb{Q}}

\newcommand{\Ker}{\operatorname{Ker}}

\newcommand{\SP}{\mathsf{SP}}

\DeclareMathOperator{\Tor}{Tor}
\DeclareMathOperator{\Inf}{Inf}

\DeclareMathOperator{\im}{Im}

\DeclareMathOperator{\compl}{Bar}

\makeatletter
\numberwithin{equation}{section}
\numberwithin{figure}{section}
\numberwithin{table}{section}
\newtheorem{thm}{Theorem}[section]
\newtheorem*{thm*}{Theorem}
\newtheorem{lemma}[thm]{Lemma}
\newtheorem{corollary}[thm]{Corollary}
\newtheorem{proposition}[thm]{Proposition}
\newtheorem{notation}[thm]{Notation}

\theoremstyle{definition} 
\newtheorem{definition}[thm]{Definition}

\newtheorem{remark}[thm]{Remark}

\title{Homology and modules of Yetter--Drinfeld braces}
\author{T.Letourmy }

\begin{document}
\begin{abstract}
    We introduce a unified theory of modules, homology and cohomology for skew braces, post-Lie algebras and Yetter--Drinfeld braces. Homology and cohomology are obtained as Tor and Ext functors in the new categories of modules. For skew braces, second cohomology classifies extensions by a trivial brace, while second homology recovers the Hopf formula of Gran, the author and Vendramin. For post-Lie algebras, suitable choices of coefficients recover the operadic homology complex of Vallette and the cohomology of Lazarev, Sheng and Tang.
\end{abstract}
\maketitle
\section{Introduction}
Braces were introduced by Rump~\cite{Rump07} as a generalisation of radical rings to study non-degenerate involutive solutions to the set-theoretic Yang--Baxter equation. Later, Guarnieri and Vendramin~\cite{tf:GV} generalised them to skew braces in the study of the non-involutive case. The starting point of this work is the following observation. Skew braces can be described either by bijective $1$-cocycles of groups~\cite{tf:GV} or by trifactorised groups~\cite{tf:BBER,BallesterEtAlCategories}. Skew braces have a Lie analogue in post-Lie algebras which can also be characterised by bijective $1$-cocycles of Lie algebras~\cite{MencattiniQuesney21} or by trifactorised Lie algebras (Proposition~\ref{tf:post-equivalence}). At the level of Hopf algebras the two descriptions lead to different notions. Ordinary bijective $1$-cocycles of Hopf algebras correspond to Hopf braces~\cite{tf:AGV}. Over a field, trifactorised Hopf algebras correspond to the Yetter--Drinfeld braces of Ferri and Sciandra~\cite{ferri2025matched}, as we show in Theorem~\ref{tf:yd-equivalence}.

Lebed and Vendramin~\cite{LebedVendraminLNDSolutions} studied the homology and cohomology of left non-degenerate set-theoretic solutions to the Yang--Baxter equation. For linear cycle sets, equivalently braces, they constructed a bicomplex computing cohomology with trivial coefficients~\cite{LebedVendramin2016}. They showed that the second cohomology group classifies central extensions. Guccione, Guccione and Valqui~\cite{GuccioneGuccioneValqui} extended their work to extensions by trivial ideals with possibly nontrivial actions. For skew braces, Nishant and Yadav~\cite{MR4604853} introduced a second cohomology group which classifies extensions by a trivial brace with a given good triplet of actions. In joint work with Vendramin~\cite{MR4697968}, the author used this cohomology to study Schur covers. Belwal, Rathee and Singh~\cite{BelwalRatheeSingh} related it to the cohomology of relative Rota--Baxter groups, and Rathee and Yadav~\cite{RatheeYadav2026} compared it with the cohomology of the associated semidirect product group. On the homology side, Gran, Vendramin and the author~\cite{MR4957731} computed the second homology of a skew brace by a Hopf formula. To recover these results within a common theory of homology and cohomology in all degrees, we first need a suitable notion of module over a skew brace.

 Zhu~\cite{ZhuHopfBraces} considered modules over Hopf braces. The specialisation to skew braces was used in~\cite{MR4697968} to study Schur covers. Rathee and Udeep~\cite[Example~4.9]{RatheeUdeepRepresentations} use this description to determine how many irreducible complex representations of each dimension occur for a brace of order $p^2$. They also compute these multiplicities for skew braces of order $pq$, where $p>q$ are primes~\cite{RatheeUdeepPQ}. With this definition, a representation amounts to a representation of the semidirect product group associated to the skew brace~\cite{KozakaiTsangRepresentations,BallesterEtAlRepresentations}. This raises the question of how to keep track of the trifactorisation in the module structure. Ballester-Bolinches, Esteban-Romero and P\'erez-Altarriba~\cite{BallesterEtAlRepresentations} approach this question by introducing representations of trifactorised groups. We introduce a new notion of module over a skew brace that incorporates the trifactorisation through two idempotent endomorphisms on the module. The representations considered above arise as special cases in which both idempotents act by zero (Remark~\ref{rem:module-literature-comparison}).

Skew braces, post-Lie algebras and Yetter--Drinfeld braces are instances of section pairs. A section pair in a category $\mathcal C$ consists of an object $X$ and two idempotent endomorphisms $\xi,\zeta:X\to X$ satisfying $\xi\circ\zeta=\xi$, and $\zeta\circ\xi=\zeta$ (Definition~\ref{def:idempair}).

Let $\widehat S=(S,\xi,\zeta)$ be a section pair in the category of $k$-algebras for $k$ a commutative ring. The monoid $L=\{1,e,f\}$, with $e^2=e$, $f^2=f$, $ef=e$, and $fe=f$, acts on $S$ by $e\cdot s=\xi(s)$ and $f\cdot s=\zeta(s)$. We define left and right modules over the section pair to be left and right modules over the smash product $\Lambda_S=S\#k[L]$ (Definition~\ref{def:algebramodules}). When $S$ is equipped with an augmentation preserved by $\xi$ and $\zeta$,
cohomology is obtained as the derived functor
$\operatorname{Ext}^{\bullet}_{\Lambda_S}(k,-)$ of $\Hom_{\Lambda_S}(k,-)$, where $S$ acts on $k$ through its augmentation and both idempotents act as the identity. Dually, we define homology as the derived functor $\Tor^{\Lambda_S}_\bullet(-,k)$ of $-\otimes_{\Lambda_S}k$. In particular, homology and cohomology can be computed using a projective resolution. We introduce a normalised bar complex for section pairs which yields explicit formulas (see Subsection~\hyperref[constr:section-pair-bar]{\ref*{Sec:cohosecpairgroups}}).

For a section pair of groups $(\Gamma,\xi,\zeta)$---in particular for skew braces---we apply these definitions to the group algebra $k[\Gamma]$, extending $\xi$ and $\zeta$ by $k$-linearity.
For a section pair of Lie algebras $(\mathfrak d,\xi,\zeta)$---in particular post-Lie algebras---we consider the section pair obtained after applying the universal enveloping algebra functor $(\mathcal U(\mathfrak d),\mathcal U(\xi),\mathcal U(\zeta))$.

 In the integral case $k=\Z$, when $\widehat S$ is the section pair associated with a skew brace $B$, the groups $\Ext^2_{\Lambda_S}(\Z,M)$ for  $M$ a brace module (Definition \ref{rem:brace-cobrace-modules}) classify, up to equivalence, the extensions of $B$ (Corollary~\ref{cor:extensions-cohomology-classification}). Under this correspondence, addition in $\Ext^2_{\Lambda_S}$ agrees with the Baer sum of extensions (Proposition~\ref{prop:nishant-yadav-comparison}). Moreover, we show that for what we call \emph{diagonal modules} (Definition~\ref{def:diagonal-coefficients}), homology and cohomology agree with the relative homology and cohomology in the sense of Takasu~\cite{MR110742} (Subsection~\ref{subsec:diagonal-coefficients}). For every extension of skew braces,  we show in Theorem~\ref{thm:diagonal-five-term} that homology and cohomology admit five-term exact sequences of Lyndon–Hochschild–Serre type. In particular, Corollary~\ref{thm:five-hopf} identifies our second integral homology with the categorical homology of $B$ relative to abelianisation~\cite[\S6]{MR4957731}. This allows us to characterise universal central extensions (Proposition~\ref{prop:five-kernel-criterion}). For finite perfect skew braces, the universal central extensions are precisely the Schur covers (Corollary~\ref{cor:five-schur-universal}).
 
  In the last section we extend the Chevalley--Eilenberg complex to post-Lie algebras (Proposition~\ref{lie:ce-comparison}).
Over a field of characteristic zero, Vallette's post-Lie homology~\cite[Appendix, \S3.2]{VallettePostLieHomology} and the deformation cohomology of Lazarev, Sheng and Tang~\cite[\S3]{LazarevShengTangPostLie} arise as special cases of our theory (Propositions~\ref{lie:vallette-homology} and~\ref{lie:lst-cohomology}, respectively).
\section{Skew braces, post-Lie algebras, Yetter-Drinfeld braces and trifactorisation}
\label{sec:motivation}
\begin{definition}
A \emph{skew brace} is a set $B$ with group structures $(B,+)$ and
$(B,\circ)$ satisfying
\begin{equation*}
a\circ(b+c)=a\circ b-a+a\circ c.
\end{equation*}
Despite being written additively, the first group is not assumed abelian. We write $B_+$ and $B_\circ$
for the two groups and $0$ for their common identity.
\end{definition}
\begin{notation}
    The maps
$\lambda_a(b)=-a+a\circ b$ form an action
$\lambda:B_\circ\to\operatorname{Aut}(B_+)$. We will denote the semi-direct product $\Gamma_B=B_+\rtimes_\lambda B_\circ$ and call it the ambient group of the skew brace $B$.
\end{notation}

\begin{definition}
\label{def:idempair}
A \emph{section pair} in a category $\mathcal{C}$ is a triple
$(X,\xi_X,\zeta_X)$ consisting of an object $X$ and two endomorphisms satisfying
\[
 \xi_X^2=\xi_X,\qquad \zeta_X^2=\zeta_X,\qquad
 \xi_X\zeta_X=\xi_X,\qquad \zeta_X\xi_X=\zeta_X.
\]
A morphism of section pairs $f:(X,\xi_X,\zeta_X)\to(Y,\xi_Y,\zeta_Y)$
is a morphism $f:X\to Y$ such that $f\xi_X=\xi_Yf$ and $f\zeta_X=\zeta_Yf$.
We denote this category by $\SP(\mathcal{C})$.
\end{definition}
\begin{remark}
A section pair of groups $(\Gamma,\xi,\zeta)$ corresponds to a group action together with a nonabelian $1$-cocycle. Indeed, we have $\Gamma=\ker\xi\rtimes \im\xi$ with $\im\xi$ acting on $\ker\xi$ by conjugation. The map $\zeta|_{\im\xi}$ has the form $q\mapsto(\pi(q),q)$. The map $\pi$ is a 1-cocycle because $\zeta$ is a morphism.
Conversely, an action of a group $Q$ on $K$ by automorphisms and a $1$-cocycle $\pi:Q\to K$ give the section pair on $K\rtimes Q$ with $\xi(a,q)=(1,q)$ and $\zeta(a,q)=(\pi(q),q)$.

Similarly, for a section pair of Lie algebras the adjoint action $x\cdot a=[x,a]$ of $\im\xi$ on $\ker \xi$ and the linear map $\pi(x)=\zeta(x)-x$ satisfy the $1$-cocycle identity
\[
 \pi([x,y])=x\cdot\pi(y)-y\cdot\pi(x)+[\pi(x),\pi(y)].
\]
Conversely, an action of a Lie algebra $\mathfrak g$ on a Lie algebra
$\mathfrak n$ by derivations and a $1$-cocycle
$\pi\colon \mathfrak g\to\mathfrak n$ for this action give a section pair
on $\mathfrak n\rtimes\mathfrak g$ with $\xi(a,x)=(0,x)$ and
$\zeta(a,x)=(\pi(x),x)$.

As we will see, for noncocommutative Hopf algebras, section pairs and ordinary Hopf 1-cocycles can differ.
\end{remark}
\begin{definition}
A \emph{trifactorised pair} of groups is a section pair $(\Gamma,\xi,\zeta)$ such that the map
\begin{equation}\label{tf:group-factor}
 \Phi:\im\xi\times \im\xi\longrightarrow \Gamma,\qquad (x,y)\longmapsto\zeta(x)y
\end{equation}
is a bijection.
\end{definition}
Let $K=\ker\xi=\ker\zeta$, $Q=\im\xi$ and $D=\im\zeta$. Then
$\Gamma=K\rtimes Q=K\rtimes D$. The restrictions $\zeta|_Q:Q\to D$
and $\xi|_D:D\to Q$ are inverse isomorphisms. Thus~\eqref{tf:group-factor}
is bijective exactly when $\Gamma=DQ$ and $D\cap Q=\{1\}$, giving
\[
\Gamma=KQ=KD=DQ,\qquad
K\cap Q=K\cap D=D\cap Q=\{1\}.
\]
Conversely, given such a factorisation with $K$ normal in $\Gamma$, define $\xi(x)\in Q$ and $\zeta(x)\in D$ to be the unique representatives of $xK$ in $Q$ and $D$, respectively. Since the quotient map restricts to isomorphisms on $Q$ and $D$, these are endomorphisms of $\Gamma$ and satisfy the section-pair identities. The following proposition was shown in~\cite{BallesterEtAlCategories}.

\begin{proposition}\label{tf:group-equivalence}
The category of skew braces is equivalent to the category of trifactorised
pairs of groups.
\end{proposition}
\begin{remark}
    Through this equivalence, to a skew brace $B$  corresponds the trifactorised pair $(\Gamma_B,\xi_B,\zeta_B)$ where $\xi_B(a,x)=(0,x)$ and $\zeta_B(a,x)=(x,x)$.
Throughout, when no confusion may arise, we use the same letter $B$ for a skew brace and its associated section pair $(\Gamma_B,\xi_B,\zeta_B)$.
\end{remark}
Skew braces are not the only structures that can be described through tri-factorisation.
Throughout the rest of the paper, unless specified otherwise, $k$ denotes a commutative ring with unity and Lie algebras are taken over $k$.
A \emph{post-Lie algebra} consists of a Lie algebra $(\mathfrak a,[-,-])$
and a $k$-bilinear operation $\triangleright$ such that, with
\[
\{x,y\}=[x,y]+x\triangleright y-y\triangleright x,
\]
one has
\begin{align}
x\triangleright[y,z]
 &=[x\triangleright y,z]+[y,x\triangleright z],\label{tf:post-der}\\
\{x,y\}\triangleright z
 &=x\triangleright(y\triangleright z)
   -y\triangleright(x\triangleright z).\label{tf:post-action}
\end{align}
These identities imply that $\{-,-\}$ is a Lie bracket~\cite[Proposition~2.2]{tf:EFLM}. We write
$\mathfrak a_\circ=(\mathfrak a,\{-,-\})$. Equivalently,
$\ell_x(y)=x\triangleright y$ defines a Lie algebra homomorphism
$\ell:\mathfrak a_\circ\to\operatorname{Der}(\mathfrak a)$ and the identity
map is a bijective Lie-algebra $1$-cocycle.
\begin{definition}
A trifactorised pair of Lie algebras is a section pair $(\mathfrak d,\xi,\zeta)$ such that the map
\begin{equation}\label{tf:lie-factor}
 \Phi:\im(\xi)\oplus\im(\xi)\longrightarrow\mathfrak d,\qquad
 (x,y)\longmapsto\zeta(x)+y
\end{equation}
is an isomorphism of $k$-modules.
\end{definition}

\begin{proposition}\label{tf:post-equivalence}
The category of post-Lie algebras is equivalent to the category of trifactorised pairs of Lie
algebras.
\end{proposition}
\begin{proof}
For a post-Lie algebra, take
$\mathfrak d=\mathfrak a\rtimes_{\ell}\mathfrak a_\circ$, with bracket
\[
[(a,x),(b,y)]
=([a,b]+x\triangleright b-y\triangleright a,\{x,y\}).
\]
Define $\xi(a,x)=(0,x)$ and $\zeta(a,x)=(x,x)$. These maps satisfy
the section-pair identities. The map $\xi$ is clearly a Lie algebra endomorphism and $\zeta$ is also one because
$\{x,y\}=[x,y]+x\triangleright y-y\triangleright x$.
Identifying $\im\xi$ with $\mathfrak a_\circ$, the map $\Phi$ is $(x,y)\mapsto(x,x+y)$ and has inverse $(a,b)\mapsto(a,b-a)$.

Conversely, take a trifactorised pair of Lie algebras $(\mathfrak d,\xi,\zeta)$. Let $\mathfrak g=\operatorname{im}\xi$ and $\mathfrak n=\ker\xi$.
There is an isomorphism of $k$-modules
$\pi:\mathfrak g\to\mathfrak n$ given by $\pi(x)=\zeta(x)-x$ whose inverse is the restriction to $\mathfrak n$ of the map $\Phi(x,y) \mapsto x$.
Let $\rho:\mathfrak g\to\operatorname{Der}(\mathfrak n)$ be the adjoint action. We have
\[
\pi([x,y])=[\pi(x),\pi(y)]+
\rho(x)\pi(y)-\rho(y)\pi(x).
\]
Let $\{a,b\}=\pi([\pi^{-1}(a),\pi^{-1}(b)])$ and define
$a\triangleright b=\rho(\pi^{-1}a)b$ on $\mathfrak n$.
The derivation property and the representation identity for $\rho$
are exactly~\eqref{tf:post-der} and~\eqref{tf:post-action}.
A post-Lie morphism induces a morphism of the associated section pairs. Conversely, a morphism of section pairs respects $\pi$ and the adjoint actions, so its restriction to $\ker\xi$ is a post-Lie morphism. The canonical semidirect product decompositions make these functors inverse up to natural isomorphism.
\end{proof}

A similar correspondence holds between Yetter--Drinfeld braces and trifactorised section pairs of Hopf algebras. Assume here that $k$ is a field. Recall first that a \emph{Hopf brace} over $k$ consists of two Hopf algebra
structures $(H,\cdot,1,\Delta,\varepsilon,S)$ and
$(H,\bullet,1,\Delta,\varepsilon,T)$ over $k$ on the same coalgebra, with
\begin{equation}\label{tf:hopf-brace}
a\bullet(b\cdot c)
 =(a_1\bullet b)\cdot S(a_2)\cdot(a_3\bullet c).
\end{equation}
These were introduced in~\cite{tf:AGV}. Outside the cocommutative case,
an action associated with a Hopf brace need not produce a Hopf
``semidirect product". The corresponding notion is that of a Yetter--Drinfeld brace introduced by Ferri and
Sciandra~\cite{ferri2025matched}.

Start with the ordinary Hopf algebra
$H^\bullet=(H,\bullet,1,\Delta,\varepsilon,T)$ and require that
$(H,\cdot,1,\Delta,\varepsilon,S)$ is not necessarily a Hopf algebra, but a Hopf algebra object in
the category ${}^{H^\bullet}_{H^\bullet}\mathcal{YD}$ of left-left Yetter--Drinfeld modules over $H^\bullet$ for the action and coaction
\begin{equation*}
a\rightharpoonup b=S(a_1)\cdot(a_2\bullet b),
\qquad \delta(a)=a_1\bullet T(a_3)\otimes a_2.
\end{equation*}
In addition to~\eqref{tf:hopf-brace}, the map
\[
a\leftharpoonup b=T(a_1\rightharpoonup b_1)\bullet a_2\bullet b_2
\]
must satisfy
\begin{equation}\label{tf:yd-extra}
(a_1\rightharpoonup b_1)\otimes(a_2\leftharpoonup b_2)
=(a_2\rightharpoonup b_2)\otimes(a_1\leftharpoonup b_1).
\end{equation}
Morphisms preserve the ordinary Hopf structure and the second product.
For cocommutative coalgebras, this notion agrees with cocommutative Hopf
braces. In general the second product need not give an ordinary Hopf
algebra in $k$-modules.
\begin{definition}[{\cite[Section~2.1]{ferri2025matched}}]
Let $H$ be a Hopf algebra.
A \emph{matched pair of actions on $H$} consists of a left $H$-action
$\rightharpoonup$ and a right $H$-action $\leftharpoonup$ on $H$,
both of which are coalgebra maps $H\otimes H\to H$, such that
\begin{align}
 a\rightharpoonup1
 &=\varepsilon(a)1,\qquad 1\leftharpoonup a=\varepsilon(a)1,
 \label{tf:matched-units}\\
 a\rightharpoonup(bc)
 &=(a_1\rightharpoonup b_1)
   ((a_2\leftharpoonup b_2)\rightharpoonup c),
 \label{tf:matched-left-product}\\
 (ab)\leftharpoonup c
 &=(a\leftharpoonup(b_1\rightharpoonup c_1))
   (b_2\leftharpoonup c_2),
 \label{tf:matched-right-product}\\
 (a_1\rightharpoonup b_1)\otimes(a_2\leftharpoonup b_2)
 &=(a_2\rightharpoonup b_2)\otimes(a_1\leftharpoonup b_1),
 \label{tf:matched-coalgebra}\\
 ab&=(a_1\rightharpoonup b_1)(a_2\leftharpoonup b_2)
 \label{tf:matched-factorisation}
\end{align}
for all $a,b,c\in H$.
Morphisms are Hopf algebra maps preserving both actions.
\end{definition}

Ferri and Sciandra prove that the category of matched pairs of actions
on Hopf algebras is equivalent to the category of Yetter--Drinfeld
braces~\cite[Section~3]{ferri2025matched}.

\begin{definition}
A trifactorised pair of Hopf algebras is a section pair $(D,\xi,\zeta)$  such that the coalgebra map
\[
 \Phi:\im(\xi)\otimes \im(\xi)\longrightarrow D,\qquad
 a\otimes b\longmapsto\zeta(a)b
\]
is bijective.
\end{definition}
The following theorem reformulates the double cross product with a projection description
of Yetter--Drinfeld braces~\cite{LiMatchedPairsYangBaxter}
as an equivalence with the category of trifactorised pairs of Hopf algebras.
\begin{thm}
\label{tf:yd-equivalence}
The category of Yetter--Drinfeld braces is equivalent
to the category of trifactorised pairs of Hopf algebras.
\end{thm}
\begin{proof}
We show that matched pairs of
actions on Hopf algebras are equivalent to trifactorised pairs.

Let $(D,\xi,\zeta)$ be trifactorised, let $H=\operatorname{im}\xi$,
and write $m,\varepsilon,T$ for the product, counit and antipode of $H$.
The map $\Phi(a\otimes b)=\zeta(a)b$ is a coalgebra isomorphism.
Thus, we have the following coalgebra map
\[
 r:H\otimes H\longrightarrow H\otimes H,\qquad
 r(a\otimes b)=\Phi^{-1}(a\zeta(b)).
\]
Define
\[
 \rightharpoonup=(\mathrm{id}\otimes\varepsilon)r,\qquad
 \leftharpoonup=(\varepsilon\otimes\mathrm{id})r.
\]
These are coalgebra maps and
$r(a\otimes b)=(a_1\rightharpoonup b_1)\otimes(a_2\leftharpoonup b_2)$.
The map $r$ satisfies
\[
\begin{aligned}
 r(m\otimes\mathrm{id})
 &=(\mathrm{id}\otimes m)(r\otimes\mathrm{id})(\mathrm{id}\otimes r),\\
 r(\mathrm{id}\otimes m)
 &=(m\otimes\mathrm{id})(\mathrm{id}\otimes r)(r\otimes\mathrm{id}).
\end{aligned}
\]

Indeed, to prove the first identity, take $a,b,c\in H$ and write
\[
 r(b\otimes c)=\sum_i u_i\otimes v_i,\qquad
 r(a\otimes u_i)=\sum_j p_{ij}\otimes q_{ij}.
\]
By the definition of $r$,
\[
 ab\zeta(c)
 =\sum_i a\zeta(u_i)v_i
 =\sum_{i,j}\zeta(p_{ij})q_{ij}v_i.
\]
Applying $\Phi^{-1}$ gives
\begin{align*}
 r(ab\otimes c)
 &=\sum_{i,j}p_{ij}\otimes q_{ij}v_i\\
 &=(\mathrm{id}\otimes m)(r\otimes\mathrm{id})(\mathrm{id}\otimes r)
   (a\otimes b\otimes c).
\end{align*}
The second identity follows similarly by rewriting $a\zeta(b)\zeta(c)$.

Applying $\mathrm{id}\otimes\varepsilon$ and $\varepsilon\otimes\mathrm{id}$
to these identities gives the action laws and
identities~\eqref{tf:matched-left-product}--\eqref{tf:matched-right-product}.
The identities~\eqref{tf:matched-units} follow from
$r(1\otimes b)=b\otimes1$ and $r(a\otimes1)=1\otimes a$,
while the coalgebra property of $r$ gives~\eqref{tf:matched-coalgebra}.
Finally, $\xi\Phi=m$ so $mr=m$,
giving~\eqref{tf:matched-factorisation}.
Thus we obtain a matched pair of actions on $H$.

Conversely, let $(H,\rightharpoonup,\leftharpoonup)$ be such a matched
pair of actions. The two actions make the two copies of $H$ a matched
pair of Hopf algebras in the sense of Majid~\cite[Definition~7.2.1 and Theorem~7.2.2]{Majid1995}. The associated double cross
product $D=H\bowtie H$ has the tensor
product coalgebra and multiplication
\[
 (a\otimes b)(c\otimes d)
 =a(b_1\rightharpoonup c_1)\otimes(b_2\leftharpoonup c_2)d.
\]
Its antipode is
$T_D(a\otimes b)=(1\otimes T(b))(T(a)\otimes1)$.
Identity~\eqref{tf:matched-factorisation} makes the product $m:D\to H$ a Hopf morphism.
Since the two canonical inclusions of $H$ are Hopf morphisms, so are
\[
 \xi(a\otimes b)=1\otimes ab,\qquad
 \zeta(a\otimes b)=ab\otimes1.
\]
They satisfy $\xi^2=\xi$, $\zeta^2=\zeta$, $\xi\zeta=\xi$ and
$\zeta\xi=\zeta$. Identifying $\operatorname{im}\xi$ with $H$ through
$a\mapsto1\otimes a$, their factorisation map is
\[
 \Phi(a\otimes b)
 =\zeta(1\otimes a)(1\otimes b)
 =(a\otimes1)(1\otimes b)=a\otimes b.
\]
Hence $(D,\xi,\zeta)$ is trifactorised.

A morphism of section pairs restricts to a matched-pair morphism
on $\operatorname{im}\xi$, and a matched-pair morphism $g$ induces a morphism of section pairs
$g\otimes g$. 

Applying the two functors in succession to a matched pair recovers its
original actions under the identification $H\cong\operatorname{im}\xi$.
Applying them in the opposite order to $(D,\xi,\zeta)$ gives a pair
naturally isomorphic to $(D,\xi,\zeta)$ via the Hopf isomorphism
$\Phi:H\bowtie H\to D$, which commutes with both idempotents.
This proves the equivalence.
\end{proof}

\section{Modules and (co)homology of section pairs of algebras}
\subsection{Modules}
The structure of a section pair of algebras can be encoded in the
multiplication of a larger algebra.

Let $L=\{1,e,f\}$ be the monoid with relations
\[
e^2=e,\qquad f^2=f,\qquad ef=e,\qquad fe=f.
\]
Let $\widehat S=(S,\xi,\zeta)$ be a section pair of
$k$-algebras. The action
$e\cdot s=\xi(s)$ and $f\cdot s=\zeta(s)$ yields the smash
product algebra $\Lambda_S=S\#k[L]$, with underlying $k$-module
$S\otimes_k k[L]$ and multiplication
\[
(s\#\ell)(t\#m)=s(\ell\cdot t)\#\ell m.
\]
With its copy of $S$ and the elements $1\#e,1\#f$,
$\Lambda_S$ determines the original section pair through the identities
\[
(1\#e)(s\#1)=\xi(s)\#e,\qquad
(1\#f)(s\#1)=\zeta(s)\#f.
\]

\begin{definition}
\label{def:algebramodules}
A \emph{left (respectively, right) module over the section pair $\widehat{S}$}
is a left (respectively, right) $\Lambda_S$-module.

Let $M$ be a left $k[L]$-module. A \emph{left $\widehat S$-module on $M$} is a left $\Lambda_S$-module structure on $M$ extending the given $k[L]$-action.
Dually, for a right $k[L]$-module $N$, a \emph{right $\widehat S$-module on $N$} is a right $\Lambda_S$-module structure on $N$ extending the given right $k[L]$-action.
\end{definition}
\begin{definition}\label{rem:brace-cobrace-modules}
For a $k$-module $M$, let $T_M$ and $W_M$ denote $M\oplus M$ with the left and right $k[L]$-actions given respectively by
\[
\begin{aligned}
 & e(a,b)=(0,b), & f(a,b)&=(b,b),\\
 & (a,b)e=(0,b), & (a,b)f&=(0,a+b).
\end{aligned}
\]
A left $\widehat S$-module $P$ is called a \emph{brace module} if its restriction to $k[L]$ is isomorphic to $T_M$ for some $M$. Dually, a right $\widehat S$-module $N$ is called a \emph{cobrace module} if its restriction is isomorphic to $W_M$ for some $M$.
\end{definition}

\begin{remark} Brace modules are precisely the $\Lambda_S$-modules $M$ for which the triple $(M,e,f)$ is trifactorised. Cobrace modules are the ones that verify the dual condition to trifactorisation that we call cotrifactorisation. Explicitly, cotrifactorisation requires that the map below is an isomorphism.
\[
 \qquad N\longrightarrow Ne\oplus Nf,\quad n\longmapsto(ne,nf).
\]
\end{remark}

For a left $k[L]$-module $M$, write $e$ and $f$ for the endomorphisms of $M$ induced by the corresponding elements of $L$.
Let $\mathcal E(M)$ be the subalgebra of $\End_k(M)^3$ consisting of the triples $(X,Y,Z)$ such that
\[
eX=eY=eZ=Ye\qquad\text{and}\qquad fX=fY=fZ=Zf.
\]
The following endomorphisms make $\mathcal E(M)$ a section pair of $k$-algebras
\begin{equation}
\label{eq:idempotentend}
 \xi_{\mathcal E(M)}(X,Y,Z)=(Y,Y,Z)\qquad\text{and}\qquad
 \zeta_{\mathcal E(M)}(X,Y,Z)=(Z,Y,Z).
\end{equation}
\begin{proposition}
\label{pro:repr}
Let $\widehat S=(S,\xi,\zeta)$ be a section pair of $k$-algebras and let $M$ be a left $k[L]$-module. A left $\widehat S$-module structure on $M$ is equivalent to a morphism
of section pairs of $k$-algebras
\[\widehat S\longrightarrow(\mathcal E(M),\xi_{\mathcal E(M)},\zeta_{\mathcal E(M)}).
\]
\end{proposition}
\begin{proof}
    Equip $M$ with a left $\Lambda_S$-module structure extending its given
$k[L]$-action. The action restricts to an $S$-action \[\rho\colon S\to \End_k(M);\qquad s\mapsto (m\mapsto (s\#1)m).\]
    Then we have a morphism of section pairs of $k$-algebras
    \[\widehat S\longrightarrow(\mathcal E(M),\xi_{\mathcal E(M)},\zeta_{\mathcal E(M)});\qquad s\longmapsto\bigl(\rho(s),\rho(\xi(s)),\rho(\zeta(s))\bigr).\]
    Conversely, given a morphism $\psi\colon \widehat S\longrightarrow(\mathcal E(M),\xi_{\mathcal E(M)},\zeta_{\mathcal E(M)}),$ write $\psi_1$ for the first coordinate of $\psi$. We have a $\Lambda_S$-module structure on $M$ given by $(s\# \ell)m=\psi_1(s)(\ell\cdot m)$.
    
\end{proof}
\begin{remark}
For a right $k[L]$-module $N$, denote by $\mathcal E^{\mathrm{op}}(N)$ the subalgebra of $(\End_k(N)^{\mathrm{op}})^3$ consisting of the triples $(X,Y,Z)$ satisfying the following identities in $\End_k(N)$
\[
 Xe=Ye=Ze=eY,\qquad
 Xf=Yf=Zf=fZ.
\]
Its idempotents are given by~\eqref{eq:idempotentend}.
As in the left module case, right $\widehat S$-module structures on $N$ correspond bijectively to morphisms of section pairs of $k$-algebras
\[
 \psi\colon\widehat S\longrightarrow
 \bigl(\mathcal E^{\mathrm{op}}(N),\xi_{\mathcal E^{\mathrm{op}}(N)},\zeta_{\mathcal E^{\mathrm{op}}(N)}\bigr).
\]
\end{remark}

\begin{definition}
Let $B=(\Gamma,\xi,\zeta)$ be a section pair of groups. A \emph{left (respectively, right) module over $B$} is a left (respectively, right) module over the section pair of $k$-algebras
$kB=(k\Gamma,k\xi,k\zeta)$, where $k\xi$ and $k\zeta$ are the $k$-linear extensions of $\xi$ and $\zeta$ to the group algebra $k\Gamma$.
\end{definition}
\begin{definition}
A representation of $B$ on a left $k[L]$-module $M$ is a morphism $B\longrightarrow (\mathcal E(M)^\times,\xi_{\mathcal E(M)},\zeta_{\mathcal E(M)})$. By Proposition~\ref{pro:repr}, such representations correspond bijectively to left $kB$-module structures on $M$.
If $B=(\Gamma,\xi,\zeta)$ is trifactorised, we call a representation $\Phi$ of $B$ a \emph{trifactorised representation} if
\[
 \Phi(\xi(\Gamma))\cap\Phi(\zeta(\Gamma))=1.
\]
Equivalently, the image $\Phi(\Gamma)$, with the two induced idempotents, is a trifactorised pair. 

Let $\Phi$ and $\Psi$ be representations of $B$ on $M$ and $M'$, respectively, and write $\Phi_1$ and $\Psi_1$ for their first coordinates.
A \emph{morphism of representations} from $\Phi$ to $\Psi$ is a $k[L]$-linear map $u\colon M\to M'$ such that
\[ u\Phi_1(g)=\Psi_1(g)u\quad\text{for all }g\in \Gamma.
\] 
\end{definition}

\begin{definition}\label{sbh:coefficients}
Let $B=(\Gamma,\xi,\zeta)$ be a section pair of groups and let $A$ be a $k$-module. A \emph{brace $B$-module} $T_{A,\rho}$ is a left $kB$-module on $T_A$ with $k$-linear left $\Gamma$-action $\rho$. A \emph{cobrace $B$-module} $W_{A,\tau}$ is a right $kB$-module on $W_A$ with $k$-linear right $\Gamma$-action $\tau$. When $A$ is given only as an abelian group, we take $k=\Z$. 
\end{definition}

\begin{remark}\label{rem:module-literature-comparison}
Let $B$ be a skew brace with associated trifactorised pair $(\Gamma,\xi,\zeta)$.
If $e$ and $f$ act by zero on $M$, then $\mathcal E(M)=\End_k(M)^3$.
Thus an ordinary representation $\rho\colon\Gamma\to\operatorname{GL}_k(M)$
determines a representation $\Phi$ of $(\Gamma,\xi,\zeta)$ on $M$ by
\begin{equation}\label{eq:brace-representation-triple}
 \Phi(a,x)=\bigl(\rho(a,x),\ \rho(0,x),\ \rho(x,x)\bigr)
\end{equation}
for $(a,x)\in\Gamma$.
Projection onto the first coordinate recovers $\rho$. This correspondence yields an equivalence of categories between the representations of $\Gamma$ on $M$ and the representations of $(\Gamma,\xi,\zeta)$ on $(M,0,0)$.
When $B$ is finite and $k$ is a field, these are exactly the representations of Zhu~\cite{ZhuHopfBraces} in the skew brace formulation of~\cite{MR4697968}.

Let $I=\ker(\rho|_{B_+})=\{a\in B\mid \rho(a,0)=1\}$, viewed as a subgroup of $\Gamma$ via $a\mapsto(a,0)$. According to~\cite[Definition~3.1]{BallesterEtAlRepresentations}, $\rho$ is a trifactorised group representation if its kernel satisfies
\begin{equation}
 \label{eq:trifrep}\ker\rho=\bigl(I\,\xi(\Gamma)\bigr)\cap\bigl(I\,\zeta(\Gamma)\bigr).
\end{equation}
Condition~\eqref{eq:trifrep} holds if and only if $\Phi$ is a trifactorised representation and the first projection $(X,Y,Z)\mapsto X$ is injective on $\Phi(\Gamma)$. The latter condition says exactly that $\xi$ and $\zeta$ descend to $\rho(\Gamma)$ via $\rho(g)\mapsto\rho(\xi(g))$ and $\rho(g)\mapsto\rho(\zeta(g))$, respectively.

Indeed, the right-hand side of~\eqref{eq:trifrep} is $T=\{(a,x)\in\Gamma\mid a,x\in I\}$, so we may rewrite~\eqref{eq:trifrep} as $\ker\rho=T$.
Since $\xi$ and $\zeta$ preserve $T$, this is equivalent to $\ker\rho=\ker\Phi=T$.
By~\eqref{eq:brace-representation-triple}, we have $\Phi(a,x)=1$ exactly when $\rho(0,x)=1$ and $(a,x)\in T$.  Thus $\ker\Phi=\{(a,x)\in T\mid\Phi(0,x)=1\}$, so $\ker\Phi=T$ precisely when $\Phi(0,i)=1$ for every $i\in I$. Since $\Phi(\xi(\Gamma))\cap\Phi(\zeta(\Gamma))=\{\Phi(0,i)\mid i\in I\}$, this is equivalent to $\Phi$ being trifactorised. Finally, $\ker\Phi=\ker\rho$ is equivalent to injectivity of the projection on the first coordinate of $\Phi(\Gamma)$.

\end{remark}

\begin{definition}
Let $A=(\mathfrak d,\xi,\zeta)$ be a section pair of Lie $k$-algebras. A \emph{left (respectively, right) module over $A$} is a left (respectively, right) module over the section pair of $k$-algebras
$\mathcal U(A)=(\mathcal U(\mathfrak d),\mathcal U(\xi),\mathcal U(\zeta))$ obtained by applying the universal enveloping algebra functor.

\end{definition}

\begin{definition}
A \emph{representation of $A$ on a left $k[L]$-module $M$}
is a morphism of section pairs of Lie $k$-algebras
\[
 A\longrightarrow
 \bigl(\mathcal E(M)^-,\xi_{\mathcal E(M)},\zeta_{\mathcal E(M)}\bigr),
\]
where $\mathcal E(M)^-$ denotes the Lie algebra with bracket $[u,v]=uv-vu$.
By Proposition~\ref{pro:repr},
these representations correspond bijectively to left $\mathcal U(A)$-module structures on $M$.
If $A=(\mathfrak d,\xi,\zeta)$ is trifactorised, we call a representation $\Phi$ of $A$ a \emph{trifactorised representation} if
\[
 \Phi(\xi(\mathfrak d))\cap\Phi(\zeta(\mathfrak d))=0.
\]
Equivalently, the image $\Phi(\mathfrak d)$, with the two induced idempotents, is a trifactorised pair of Lie algebras.

Let $\Phi$ and $\Psi$ be representations of $A$ on $M$ and $M'$, respectively, with first coordinates $\Phi_1$ and $\Psi_1$.
A \emph{morphism of representations} from $\Phi$ to $\Psi$ is a $k[L]$-linear map $u\colon M\to M'$ such that
\[
 u\Phi_1(x)=\Psi_1(x)u\quad\text{for all }x\in\mathfrak d.
\]
\end{definition}

\subsection{Section pairs of augmented algebras}
\label{Sec:cohosecpairgroups} An augmented $k$-algebra is a
unital $k$-algebra $R$ together with a unital $k$-algebra map
$\varepsilon:R\to k$. Morphisms of augmented algebras commute with the augmentation. Any $k$-module $V$ becomes a left $R$-module via $rv=\varepsilon(r)v$.
Unless another ring is specified,
tensor products and linear maps are over $k$.

\begin{definition}\label{def:augmented-theory}
For a left $R$-module $M$ and a right $R$-module $N$, define
\[
 H^n(R,M)=\Ext_R^n(k,M),
 \qquad
 H_n(R,N)=\Tor_n^R(N,k),\qquad n\geq0.
\]
\end{definition}

Thus homology and cohomology are, respectively, the left derived functors
of $N\mapsto N\otimes_R k$ and the right derived functors of
$M\mapsto\Hom_R(k,M)$. If $I=\ker\varepsilon$, their
values in degree zero are
\[
 H_0(R,N)=N/NI,
 \qquad
 H^0(R,M)=\{m\in M:Im=0\}.
\]
For a projective resolution $P_\bullet\to k$
in left $R$-modules, they are computed by
\[
 H_n(R,N)=H_n(N\otimes_RP_\bullet),
 \qquad
 H^n(R,M)=H^n\Hom_R(P_\bullet,M).
\]
This is the usual convention for augmented algebras; see
\cite[Chapter~X]{CartanEilenberg}.

For $R=kG$, these definitions recover group homology and cohomology.
For a Lie $k$-algebra $\mathfrak g$, taking $R=\mathcal U(\mathfrak g)$
gives Lie algebra homology and cohomology~\cite[Chapter~XIII]{CartanEilenberg}.

The following duality result is given in~\cite[Chapter~VI, Proposition~5.1]{CartanEilenberg}.
\begin{thm}\label{thm:uct}
Let $N$ be a right $R$-module and $A$ an injective $k$-module.
For every $n\geq0$, there is an isomorphism
\begin{equation*}
 H^n(R,\Hom_k(N,A))
 \cong \Hom_k(H_n(R,N),A).
\end{equation*}
It is natural in $N$ and in $A$.
Here $\Hom_k(N,A)$ carries the left $R$-action
$(rf)(x)=f(xr)$.
\end{thm}
Suppose now that $\widehat S=(S,\xi,\zeta)$ is a section pair of augmented $k$-algebras with augmentation $\epsilon_\Se$. Since $\xi$ and $\zeta$ commute with $\epsilon_S$ the formula $\epsilon_{\Lambda_\Se}(s\# l)=\epsilon_\Se(s)$ is an augmentation for the algebra $\Lambda_\Se$.
\begin{definition}
    Let $N$ be a right $\widehat S$-module and $M$ a left $\widehat S$-module. Homology and cohomology of $\widehat S$ with respective coefficients in $N$ and $M$ are defined as 
\[
H_n(\widehat S,N)=\operatorname{Tor}^{\Lambda_\Se}_n(N,k)
\quad
\text{and}\quad H^n(\widehat S,M)=\operatorname{Ext}_{\Lambda_\Se}^n(k,M).
\]
\end{definition}
For a Yetter--Drinfeld brace with associated trifactorised pair
$(D,\xi,\zeta)$ as in Theorem~\ref{tf:yd-equivalence}, we apply this definition to
$(D,\xi,\zeta)$ with $D$ augmented by its Hopf counit.

\phantomsection\label{constr:section-pair-bar}
Let $\overline S=\ker\varepsilon_S$.
Using the canonical identification $S/k1\cong\ker\varepsilon_S$,
the normalised bar resolution of
$k$ as a left $S$-module~\cite[8.6.12 and Exercise~8.6.4]{MR1269324} has terms
\[
\compl_n(S)=S\otimes_k\overline S^{\otimes n}
\qquad(n\geq0)
\]
and differential
\begin{align*}
d_n(s\otimes a_1\otimes\cdots\otimes a_n)
={}&sa_1\otimes a_2\otimes\cdots\otimes a_n\\
&+\sum_{i=1}^{n-1}(-1)^i s\otimes a_1\otimes\cdots
\otimes a_i a_{i+1}\otimes\cdots\otimes a_n.
\end{align*}
The augmentation in degree zero is $\epsilon_S:S\to k$. The action of $S$ by left multiplication on the first tensor factor extends
to a left $\Lambda_\Se$-action on $\compl_n(S)$ by letting $e$ and $f$
act as $\xi^{\otimes(n+1)}$ and $\zeta^{\otimes(n+1)}$, respectively.
Thus the bar resolution is a complex of left $\Lambda_\Se$-modules.

\begin{lemma}
\label{lem:ip-induced-acyclic}
For a left
$k[L]$-module $V$ whose underlying $k$-module is projective, give
$S\otimes_k V$ its induced left
$\Lambda_S$-module structure.  Then,
\begin{enumerate}
\item If $M$ is a left $\Lambda_S$-module satisfying $M=eM+fM$, then
\[
\operatorname{Ext}_{\Lambda_S}^q(S\otimes_kV,M)=0
\qquad(q>0).
\]
\item If $N$ is a right $\Lambda_S$-module for which
\[
\mu_N:N(1-e)\longrightarrow Ne,\qquad n\longmapsto n(f-e)
\]
is injective, then
\[
\operatorname{Tor}^{\Lambda_S}_q(N,S\otimes_kV)=0
\qquad(q>0).
\]
\end{enumerate}
\end{lemma}

\begin{proof}
Identify $V=eV\oplus(1-e)V$. Both summands are projective over $k$,
being direct summands of $V$. The relations on the idempotents $e$ and $f$
give
\[
e(x,y)=(x,0),\qquad f(x,y)=(x,(1-e)fx)
\]
for $x\in eV$ and $y\in(1-e)V$.
To resolve $S\otimes_k V\cong\Lambda_S\otimes_{k[L]}V$, first tensor over $C=k[e]=ke\oplus k(1-e)$. The two orthogonal idempotents give
\[
 \Lambda_S\otimes_C V\cong
 (\Lambda_Se\otimes_k eV)\oplus(\Lambda_S(1-e)\otimes_k(1-e)V).
\]
The quotient onto $\Lambda_S\otimes_{k[L]}V$ is the map $\pi$ below. Its kernel is generated by the remaining relations $\lambda f\otimes v-\lambda\otimes fv$. As the calculation below shows, this kernel is isomorphic to $\Lambda_S(1-e)\otimes_k eV$ and is already projective.
Hence, we obtain a projective $\Lambda_S$-resolution
\begin{align*}
0\longrightarrow\Lambda_S(1-e)\otimes_k eV
\xrightarrow{\ i\ }&
 (\Lambda_Se\otimes_k eV)\oplus
 (\Lambda_S(1-e)\otimes_k(1-e)V)\\
\xrightarrow{\ \pi\ }&S\otimes_kV\longrightarrow0,
\end{align*}
where
\[
i(\lambda(1-e)\otimes x)
=\bigl(\lambda(f-e)\otimes x,
       -\lambda(1-e)\otimes(f-e)x\bigr)
\]
and
\[
\pi\bigl(\lambda e\otimes x,\mu(1-e)\otimes y\bigr)
=\lambda(1\otimes x)+\mu(1\otimes y),
\]
for $\lambda,\mu\in\Lambda_S$, $x\in eV$, and $y\in(1-e)V$.
Here $S\otimes_kV$ carries the induced left $\Lambda_S$-action.
To verify exactness, use
$\Lambda_Se=Se\oplus Sf$ and $\Lambda_S(1-e)=S(1-e)$.
The map $\pi$ then becomes
\[
(a,b,c)\longmapsto(a+b,(1\otimes(f-e))b+c)
\]
from $(S\otimes eV)\oplus(S\otimes eV)\oplus(S\otimes(1-e)V)$
to $(S\otimes eV)\oplus(S\otimes(1-e)V)$, and $i$ becomes
$b\mapsto(-b,b,-(1\otimes(f-e))b)$. In particular, the sequence is
split exact as a sequence of $k$-modules. Its first two terms are projective over $\Lambda_S$
because $eV$ and $(1-e)V$ are projective over $k$.
Since this resolution has length one, the groups
$\operatorname{Ext}_{\Lambda_S}^q(S\otimes_kV,M)$ and
$\operatorname{Tor}^{\Lambda_S}_q(N,S\otimes_kV)$ vanish for all $q>1$.
It remains to treat degree one.

After applying $\operatorname{Hom}_{\Lambda_S}(-,M)$, the map
$\operatorname{Hom}_{\Lambda_S}(i,M)$ induced by precomposition with $i$ is
\begin{align*}
\operatorname{Hom}_k(eV,eM)\oplus
\operatorname{Hom}_k((1-e)V,(1-e)M)
&\longrightarrow\operatorname{Hom}_k(eV,(1-e)M),\\
(\alpha,\beta)&\longmapsto(f-e)\circ\alpha-\beta\circ(f-e).
\end{align*}

Here we use the identifications
\begin{align*}
\operatorname{Hom}_{\Lambda_S}(\Lambda_Sp\otimes_k W,M)
&\cong\operatorname{Hom}_k(W,pM),\\
\varphi&\longmapsto\bigl(w\longmapsto\varphi(p\otimes w)\bigr),
\end{align*}
for an idempotent $p$.
The cokernel of $\operatorname{Hom}_{\Lambda_S}(i,M)$ computes
$\operatorname{Ext}_{\Lambda_S}^1(S\otimes_kV,M)$, since the projective
resolution has length one.
The condition $M=eM+fM$ says precisely that
$f-e:eM\to(1-e)M$ is surjective.
Projectivity of $eV$ then makes $\operatorname{Hom}_{\Lambda_S}(i,M)$ surjective, proving the first
assertion.

After applying $N\otimes_{\Lambda_S}-$, the first map in the resolution
has the form
\begin{align*}
N(1-e)\otimes_k eV
&\longrightarrow(Ne\otimes_k eV)\oplus(N(1-e)\otimes_k(1-e)V),\\
n\otimes x&\longmapsto
\bigl(\mu_N(n)\otimes x,-n\otimes(f-e)x\bigr).
\end{align*}
Its first component is injective when $\mu_N$ is injective, since
$eV$ is flat over $k$. Thus its kernel, which computes
$\operatorname{Tor}^{\Lambda_S}_1(N,S\otimes_kV)$, is zero.
\end{proof}

\begin{thm}
\label{thm:ip-bar-resolution}
Let $P_\bullet\to k$ be a resolution by left
$\Lambda_S$-modules. Suppose that, for every $n\geq0$, there is an isomorphism
$
 P_n\cong S\otimes_k V_n
$
of left $\Lambda_S$-modules, where $V_n$ is a left $k[L]$-module
whose underlying $k$-module is projective.
Let $M$ be a left $\Lambda_S$-module and $N$ a right $\Lambda_S$-module.
\begin{enumerate}
\item If $M=eM+fM$, then $P_\bullet\to k$ is
an $\operatorname{Hom}_{\Lambda_S}(-,M)$-acyclic resolution and
\[
 \operatorname{Ext}_{\Lambda_S}^n(k,M)
 \cong H^n\bigl(\operatorname{Hom}_{\Lambda_S}(P_\bullet,M)\bigr).
\]
\item If $\mu_N:N(1-e)\to Ne$, $n\mapsto n(f-e)$, is injective, then
$P_\bullet\to k$ is an
$N\otimes_{\Lambda_S}-$-acyclic resolution and
\[
 \operatorname{Tor}^{\Lambda_S}_n(N,k)
 \cong H_n\bigl(N\otimes_{\Lambda_S}P_\bullet\bigr).
\]
\end{enumerate}
These identifications are natural in the coefficients for every $n\geq0$.
\end{thm}

\begin{proof}
By Lemma~\ref{lem:ip-induced-acyclic}, for every $n\geq0$,
the module $P_n\cong S\otimes_k V_n$ is
$\operatorname{Hom}_{\Lambda_S}(-,M)$-acyclic when $M=eM+fM$,
and $N\otimes_{\Lambda_S}-$-acyclic when $\mu_N$ is injective. This concludes the proof by the acyclic-resolution Theorem.
\end{proof}

\begin{remark}\label{rem:ip-bar-resolution}
Every brace module and every cobrace module of Definition~\ref{rem:brace-cobrace-modules} satisfies the respective coefficient hypothesis of Theorem~\ref{thm:ip-bar-resolution}. Indeed, $T_M=eT_M\oplus fT_M$, and $\mu_{W_M}\colon M\oplus0\to0\oplus M$, $(a,0)\mapsto(0,a)$, is an isomorphism.

If $S$ is projective over $k$, the normalised bar
resolution $\compl_\bullet(S)\to k$ satisfies the
hypotheses of Theorem~\ref{thm:ip-bar-resolution}, with
$V_n=\overline S^{\otimes n}$.
Indeed, $\overline S$ is a direct summand of a projective module, so its tensor powers are projective over $k$.
Thus, for $M$ and $N$ satisfying the hypotheses of the theorem and every $n\geq0$,
\begin{equation*}
 \operatorname{Ext}_{\Lambda_S}^n(k,M)
 \cong H^n\bigl(\operatorname{Hom}_{\Lambda_S}(\compl_\bullet(S),M)\bigr),\quad
 \operatorname{Tor}^{\Lambda_S}_n(N,k)
 \cong H_n\bigl(N\otimes_{\Lambda_S}\compl_\bullet(S)\bigr).
\end{equation*}
\end{remark}

\section{Section pairs of groups}
For a section pair of groups $B=(\Gamma_B,\xi_B,\zeta_B)$, write
$H_B=\operatorname{im}\xi_B$ and $D_B=\operatorname{im}\zeta_B$.
We denote the group operation on $H_B$ by $\circ$.

We write 
$\Lambda_{B}=k\Gamma_B\#k[L]$ and $H^n(B,M):=H^n(kB,M)$ and
$H_n(B,N):=H_n(kB,N)$.
The augmentation ideal of $k\Gamma_B$ has basis
$\{g-1\mid g\in \Gamma_B\setminus\{1\}\}$, so its normalised algebra bar
resolution identifies with the normalised group bar resolution, whose term in degree $n\geq0$ is
\[
\compl_n(\Gamma_B)=k\Gamma_B\otimes_k k[(\Gamma_B\setminus\{1\})^n].
\]
The empty bracket $[\,]$ denotes $1\in k\Gamma_B$ in degree zero. For $n\geq1$, we write $[g_1|\cdots|g_n]$ for
$(g_1-1)\otimes\cdots\otimes(g_n-1)$, and
\begin{align*}
d_n[g_1|\cdots|g_n]
={}&g_1\cdot[g_2|\cdots|g_n]\\
&+\sum_{i=1}^{n-1}(-1)^i
[g_1|\cdots|g_i g_{i+1}|\cdots|g_n]
 +(-1)^n[g_1|\cdots|g_{n-1}].
\end{align*}
A symbol with any entry equal to $1$ is interpreted as zero. Since $k\Gamma_B$ is free over $k$, Remark~\ref{rem:ip-bar-resolution} applies. For a left $B$-module $M$, a right $B$-module $N$, and $n\geq0$, denote the $n$-cochains and $n$-chains by
\[
 C^n(B,M)=\operatorname{Hom}_{\Lambda_B}(\compl_n(\Gamma_B),M),\qquad
 C_n(B,N)=N\otimes_{\Lambda_B}\compl_n(\Gamma_B),
\]
respectively. 

For a group $G$ and $n\geq 1$, a map $c\colon G^n\to M$ is \emph{normalised} if $c(g_1,\ldots,g_n)=0$ whenever some $g_i$ is the identity of $G$. The elements of $C^n(B,M)$ are the normalised maps $c\colon\Gamma_B^n\to M$ satisfying
\[
 c\circ\xi_B^{\times n}=e\circ c,\qquad c\circ\zeta_B^{\times n}=f\circ c,
\]
where $\xi_B$ and $\zeta_B$ act coordinatewise. With $d^n(c)=c\circ d_{n+1}$, the groups of $n$-cocycles and $n$-coboundaries are
\[
Z^n(B,M)=\ker d^n,
\qquad
B^n(B,M)=\operatorname{im}d^{n-1},
\]
with $B^0(B,M)=0$. If $M=eM+fM$, we obtain $H^n(B,M)\cong Z^n(B,M)/B^n(B,M)$.

Similarly, in the chain complex $C_\bullet(B,N)$, let
$\partial_n=1_N\otimes d_n$ for $n\geq1$ and $\partial_0=0$.
The groups of $n$-cycles and $n$-boundaries are
\[
Z_n(B,N)=\ker\partial_n,
\qquad
B_n(B,N)=\operatorname{im}\partial_{n+1}.
\]
When the map $\mu_N$ of Lemma~\ref{lem:ip-induced-acyclic} is injective 
$H_n(B,N)\cong Z_n(B,N)/B_n(B,N)$.

By Remark~\ref{rem:ip-bar-resolution}, for the brace and cobrace modules of Definition~\ref{sbh:coefficients} the preceding bar complexes compute $H^n(B,T_{A,\rho})$ and $H_n(B,W_{A,\tau})$ for every $n\geq0$.
\subsection{Extensions of section pairs of groups}

It is well known that extensions of groups are characterised by the second cohomology groups.

More precisely given a short exact sequence of groups
\begin{equation}
\label{eq:extension}
\begin{tikzcd}
    0\arrow[r] & H \arrow[r,"\iota"] &P\arrow[r] &G \arrow[r,"p"] & 0,
\end{tikzcd}
\end{equation}
where $H$ is an abelian additive group, choose a normalised set-theoretic section $s\colon G\to P$ of $p$. Then give $H$ a $G$-module structure with action $g\cdot h= \iota^{-1}(s(g)hs(g)^{-1})$ and define the \emph{factor set} 
\[\alpha\colon G\times G\to H;\qquad(g,h)\mapsto \iota^{-1}(s(g)s(h)s(gh)^{-1}).\] The factor set thus defined verifies the 2-cocycle equation
\begin{equation}
\label{eq:2cocycle}
\alpha(g,h)+\alpha(gh,k)=g\cdot\alpha(h,k)+\alpha(g,hk)
\end{equation}
for all $g,h,k\in G$.

Conversely, let $H$ be a $G$-module and let $\alpha\colon G\times G\to H$ be a normalised $2$-cocycle. Thus $\alpha$ satisfies~\eqref{eq:2cocycle} and $\alpha(1,g)=\alpha(g,1)=0$ for every $g\in G$. The following operation makes $H\times G$ a group. 
\[
(h,g)(h',g')=(h+g\cdot h'+\alpha(g,g'),gg').
\]
This group will be written $H\rtimes_\alpha G$.
Two such extensions $H\rtimes_\alpha G$, $H\rtimes_\beta G$ are isomorphic exactly when the 2-cocycles $\alpha$ and $\beta$ are cohomologous. Or in other words, the two extensions are isomorphic if and only if
there is a map $c\colon G\to H$ such that
$\alpha(x,y)-\beta(x,y)=c(x)-c(xy)+x\cdot c(y)$.

For a fixed $G$-action on $H$, this correspondence yields a bijection between the isomorphism classes of extensions \eqref{eq:extension} inducing the action and the group $H^2(G,H)$.

As in the case of groups, we say that $\E$ is an extension of $B$ by $K$ if there is an exact sequence of section pairs 
\[
\begin{tikzcd}[ampersand replacement=\&]
    0\arrow[r] \& K \arrow[r] \&\E\arrow[r] \&B \arrow[r] \& 0,
\end{tikzcd}
\]
A homomorphism of two extensions $\E$ and $\E'$ of $B$ by $K$ is a morphism $\E\to \E'$ such that the following diagram commutes
\[
\begin{tikzcd}[ampersand replacement=\&]
0 \arrow[r]
\& K
\arrow[dr]\arrow[r]
\& \E
\arrow[d]\arrow[r]
\& B
\arrow[r]
\& 0
\\
\& 
\& \E'\arrow[ur]
\&
\&
\end{tikzcd}.
\]
In particular, a morphism of extensions of section pairs yields  morphisms of the underlying group extension. Thus, morphisms of extensions are necessarily isomorphisms. 

\begin{definition}
\label{def:surjective-idempotent-pair}
A section pair $X$ is \emph{surjective} if $\Gamma_X=D_XH_X$.
\end{definition}
\begin{remark}
\label{rem:idem-surjective-cocycles-bracoids}
Surjective section pairs correspond to surjective $1$-cocycles,
and hence to skew bracoids\GPTadd{~\cite{MartinLyonsTruman2024}}.
\end{remark}
\begin{proposition}
\label{prop:factorisation-extensions}
Let
\[
0\longrightarrow K
\xrightarrow{\iota}E
\xrightarrow{p}B
\longrightarrow0
\]
be a short exact sequence of section pairs of groups.
If $K$ and $B$ are surjective, then
$E$ is surjective. If $K$ and $B$
are trifactorised, then $E$ is trifactorised.
\end{proposition}

\begin{proof}
Identify $\Gamma_K$ with $\ker p$. Since $p$ is surjective and commutes
with the idempotents, it restricts to surjections
$D_E\to D_B$ and $H_E\to H_B$.
Moreover,
\[
D_K=\Gamma_K\cap D_E,
\qquad
H_K=\Gamma_K\cap H_E.
\]
Suppose first that $\Gamma_K=D_KH_K$ and $\Gamma_B=D_BH_B$.
For $x\in \Gamma_E$, factor $p(x)$ in $D_BH_B$ and lift its two
factors to $d\in D_E$ and $h\in H_E$. Then
$d^{-1}xh^{-1}\in \Gamma_K$, so there exist $d_0\in D_K$ and
$h_0\in H_K$ such that $
d^{-1}xh^{-1}=d_0h_0.
$ Thus, $x=(dd_0)(h_0h)\in D_EH_E$, which proves
surjectivity of $E$.

If $K$ and $B$ are trifactorised, then
$D_K\cap H_K=D_B\cap H_B=\{1\}$.
For $u\in D_E\cap H_E$, we have $p(u)\in D_B\cap H_B$,
hence $u\in \Gamma_K$. Therefore
\[
u\in \Gamma_K\cap D_E\cap H_E=D_K\cap H_K=\{1\}.
\]
Thus $D_E\cap H_E=\{1\}$.
\end{proof}

We now show that split extensions of section
pairs of groups are characterised by actions.

For a section pair of groups $B$,
let $L$ act on $\Gamma_B$ by $e\cdot g=\xi_B(g)$ and
$f\cdot g=\zeta_B(g)$. The semidirect product monoid
$\Gamma_B\rtimes L$ has multiplication
\[
(b,\ell)(b',\ell')=\bigl(b(\ell\cdot b'),\ell\ell'\bigr).
\]

\begin{definition}
\label{def:action}
Let $B$ be a section pair of groups. We say that $B$ acts by automorphisms on a group $\Gamma_K$ if there is
a monoid homomorphism
\[
\rho\colon\Gamma_B\rtimes L\longrightarrow
\operatorname{End}_{\mathbf{Grp}}(\Gamma_K).
\]
The maps $\xi_K=\rho(1,e)$ and $\zeta_K=\rho(1,f)$ make
$K=(\Gamma_K,\xi_K,\zeta_K)$ a section pair.
A morphism from $(B,K,\rho)$ to $(B',K',\rho')$ consists of a
monoid homomorphism $\varphi\colon\Gamma_B\rtimes L\to\Gamma_{B'}\rtimes L$
and a group homomorphism $u\colon\Gamma_K\to\Gamma_{K'}$ satisfying
\[
\varphi(1,\ell)=(1,\ell),\qquad
u\circ\rho(g,\ell)=\rho'(\varphi(g,\ell))\circ u
\]
for all $g\in\Gamma_B$ and $\ell\in L$. 
\end{definition}
\begin{remark}
    When $\Gamma_K$ is abelian, $\rho$ makes $\Gamma_K$ a left $B$-module over $\Z$.
\end{remark}

We regard a split epimorphism $p:P\to B$ as equipped with a chosen
section $s:B\to P$ in $\SP(\mathbf{Grp})$.
A morphism from $(p,s)$ to $(p',s')$ consists of morphisms
$u:P\to P'$ and $v:B\to B'$ satisfying
$p'\circ u=v\circ p$ and $u\circ s=s'\circ v$

\begin{proposition}
\label{prop:idem-split-extensions-actions}
The category of split epimorphisms in
$\SP(\mathbf{Grp})$ is equivalent to the category of
actions of section pairs of groups on groups.
\end{proposition}

\begin{proof}
Let $\rho$ be an action of $B$ on a group $\Gamma_K$. Put
$\theta_b=\rho(b,1)$ and $\ell\cdot x=\rho(1,\ell)(x)$, and equip
$\Gamma_K$ with the induced section pair $K$. Since $(b,1)$ is a
unit, $\theta_b$ is an automorphism. Define
\[
K\rtimes_\rho B
=
\bigl(\Gamma_K\rtimes_\theta \Gamma_B,
      \xi_K\times\xi_B,
      \zeta_K\times\zeta_B\bigr),
\]
The multiplication in $\Gamma_B\rtimes L$ gives
\[
\ell\cdot\theta_b(x)=\theta_{\ell\cdot b}(\ell\cdot x),
\]
so the maps $\xi_K\times\xi_B$ and
$\zeta_K\times\zeta_B$ are group
endomorphisms. We obtain the split exact sequence of section pairs with kernel $K$
\begin{equation}
\label{eq:semidirseq}
\begin{tikzcd}[column sep=large,ampersand replacement=\&]
0 \arrow[r]
\& K \arrow[r,"\iota"]
\& K\rtimes_\rho B
  \arrow[r,"p",shift left=1.1ex]
\& B \arrow[l,"s",shift left=1.1ex]
  \arrow[r]
\& 0,
\end{tikzcd}
\end{equation}
with $\iota(x)=(x,1)$, $p(x,b)=b$ and $s(b)=(1,b)$.

Conversely, let $p\colon P\to B$ be a split epimorphism of section
pairs with splitting $s$, and let $\iota\colon K\to P$ be its kernel
inclusion. Since $\ker p$ is stable under $L$, the formula
\[
\rho(b,\ell)(x)
=\iota^{-1}\bigl(s(b)\iota(\ell\cdot x)s(b)^{-1}\bigr)
\]
is well defined. Since $s$ is a morphism of section pairs, $\rho$ is a
$\Gamma_B\rtimes L$-action on the group $\Gamma_K$. There is an
isomorphism of split extensions
\begin{equation*}
\gamma\colon K\rtimes_\rho B
\xrightarrow{\ \sim\ }P,
\qquad
\gamma(x,b)=\iota(x)s(b),
\end{equation*}
where $\theta_b=\rho(b,1)$. This is the usual group isomorphism, and
it commutes with the idempotents because $\iota$ and $s$ do.
The isomorphisms $\gamma$ are natural and the two constructions are quasi-inverse.
\end{proof}

Applying Proposition~\ref{prop:factorisation-extensions} to
\eqref{eq:semidirseq}, we conclude that the semidirect product of two
surjective section pairs is surjective, and the semidirect product
of two trifactorised section pairs is trifactorised, for every action
in the sense of Definition~\ref{def:action}.

Suppose that $B$ is a section pair of groups, that $K$ is a
$B$-module, and that $\alpha\in Z^2(B,K)$. The module $K$ can be viewed as a section pair with the endomorphism induced by $e$ and $f$.
Since $\alpha$ is in particular a 2-cocycle of groups, one can construct the extension of section pairs
$K\rtimes_\alpha B$ of $B$ by $K$ as
$(K\rtimes_\alpha\Gamma_B,\xi,\zeta)$ with
\[
\xi(k,g)=(ek,\xi_B(g))
\quad\text{and}\quad
\zeta(k,g)=(fk,\zeta_B(g))
\]
for all $g\in\Gamma_B$ and $k\in K$. 
Applying Proposition~\ref{prop:factorisation-extensions} to the extension
$0\to K\to K\rtimes_\alpha B\to B\to0$, we conclude that
$K\rtimes_\alpha B$ is surjective when $K$ and $B$ are surjective,
and trifactorised when both are trifactorised.

Conversely, assume that $B$ is a trifactorised section pair and that
there is an extension of section pairs
\begin{equation}
\label{eq:secpairext}
\begin{tikzcd}[ampersand replacement=\&]
0 \arrow[r]
\& K \arrow[r,"\iota"]
\& \E \arrow[r,"\psi"]
\& B \arrow[r]
\& 0,
\end{tikzcd}
\end{equation}
where the underlying group $\Gamma_K$ of $K$ is abelian.
The extension~\eqref{eq:secpairext} restricts to an extension
\begin{equation*}
\begin{tikzcd}[ampersand replacement=\&]
0 \arrow[r]
\& H_K \arrow[r,"\iota_H"]
\& H_E \arrow[r,"\psi_H"]
\& H_B \arrow[r]
\& 0.
\end{tikzcd}
\end{equation*}
We start with any normalised set-theoretic section $v:H_B\to H_E$
of $\psi_H$ and define $\beta:H_B^2\to H_K$ by
\[
\beta(h,h')=\iota_H^{-1}\bigl(v(h)v(h')v(h\circ h')^{-1}\bigr).
\]
Let
\[
u(\zeta_B(h)h')=\iota(-\beta(h,h'))\zeta_E(v(h))v(h')
\]
for all $h,h'\in H_B$.
Each $g\in\Gamma_B$ has a unique expression $g=\zeta_B(h)h'$, and applying $\psi$ to the formula for $u(g)$ gives $\psi u(g)=\zeta_B(h)h'=g$. Since $v$ is normalised, we have $u(t)=v(t)$ and $u(\zeta_B(t))=\zeta_E(v(t))$ for $t\in H_B$. Since $\iota(\beta(h,h'))\in H_E$, the definition of $\beta$ gives
\[
 \xi_Eu(g)=\iota(-\beta(h,h'))v(h)v(h')=v(h\circ h')=u(\xi_B(g)).
\]
Applying $\zeta_E$ gives $\zeta_Eu(g)=\zeta_E(v(h\circ h'))=u(\zeta_B(g))$.

Since $\Gamma_K$ is abelian, conjugation by $\Gamma_E$ on $\Gamma_K$
factors through $\Gamma_B$, giving the action
\[
b\cdot x=\iota^{-1}\bigl(u(b)\iota(x)u(b)^{-1}\bigr),
\qquad b\in\Gamma_B,\quad x\in \Gamma_K.
\]
Since $u$ commutes with the idempotents, $K$ can be viewed as a $B$-module with $e$ and $f$ acting on $\Gamma_K$ as $\xi_K$ and $\zeta_K$, respectively.
With $\alpha:\Gamma_B^2\to \Gamma_K$ defined by
\[
\alpha(b,b')=\iota^{-1}\bigl(u(b)u(b')u(bb')^{-1}\bigr)
\]
for all $b,b'\in\Gamma_B$, we have
\begin{equation}
\label{eq:eqfactorsettrf}
e\alpha=\alpha(\xi_B\times\xi_B)
\quad\text{and}\quad
f\alpha=\alpha(\zeta_B\times\zeta_B).
\end{equation}
This is the usual factor-set construction for groups, so $\alpha$
satisfies the cocycle equation~\eqref{eq:2cocycle} for the action
just defined. Together with~\eqref{eq:eqfactorsettrf}, this gives
$\alpha\in Z^2(B,K)$.

In fact the extension
\[
\begin{tikzcd}[ampersand replacement=\&]
0\arrow[r] \& K\arrow[r]
\& K\rtimes_\alpha B\arrow[r]
\& B\arrow[r] \& 0
\end{tikzcd}
\]
is equivalent to the extension~\eqref{eq:secpairext} through the morphism
\[
\Gamma_K\rtimes_\alpha\Gamma_B\longrightarrow\Gamma_E,
\qquad (x,g)\longmapsto\iota(x)u(g).
\]
This associates an element of $Z^2(B,K)$ to every extension,
after choosing a section as above.
\begin{proposition}
\label{prop:cohomologous-extension-cocycles}
Let $\alpha,\alpha_1\in Z^2(B,K)$.
The extensions $K\rtimes_\alpha B$ and $K\rtimes_{\alpha_1}B$
of $B$ by $K$ are equivalent if and only if
$\alpha-\alpha_1\in B^2(B,K)$.
\end{proposition}
\begin{proof}
Suppose there is an isomorphism
\[
\begin{tikzcd}[ampersand replacement=\&]
0 \arrow[r]
\& K \arrow[dr]\arrow[r]
\& K\rtimes_\alpha B \arrow[d,"F"]\arrow[r]
\& B \arrow[r]
\& 0
\\
\& \& K\rtimes_{\alpha_1}B\arrow[ur] \& \&
\end{tikzcd}.
\]
By the commutativity of the diagram, there exists a map
$h:\Gamma_B\to \Gamma_K$ with $h(1)=0$ such that
$F(x,g)=(x+h(g),g)$.
Since $F$ is a morphism of section pairs of groups,
\[
eh=h\xi_B\quad\text{and}\quad fh=h\zeta_B
\]
and
\[
\alpha(g,g')-\alpha_1(g,g')
=h(g)+g\cdot h(g')-h(gg')
\]
for all $g,g'\in\Gamma_B$.

Conversely, if $\alpha-\alpha_1=d^1h$ for a normalised
$1$-cochain $h:\Gamma_B\to \Gamma_K$, then
$F(x,g)=(x+h(g),g)$ defines an isomorphism of extensions.
\end{proof}
\begin{corollary}
\label{cor:extensions-cohomology-classification}
Let $B$ be a trifactorised pair of groups and let $K$ be a left
$B$-module with $K=eK+fK$.  There is a bijection between
$H^2(B,K)$ and the equivalence classes of extensions of $B$ by
$(K,e,f)$ inducing the given $B$-action.
\end{corollary}
\begin{proof}
The construction following~\eqref{eq:secpairext} associates every
extension with a cocycle, and
Proposition~\ref{prop:cohomologous-extension-cocycles} identifies
equivalent extensions with cohomologous cocycles. Since $K=eK+fK$, Remark~\ref{rem:ip-bar-resolution} identifies the quotient
$Z^2(B,K)/B^2(B,K)$ with $H^2(B,K)$.
\end{proof}

\subsection{Baer sum}
\label{subsec:nishant-yadav-comparison}
We have described extensions of skew braces in terms of section pairs. Nishant and Yadav~\cite{MR4604853} describe such extensions through the point of view of skew braces.

 Let $A$ be an abelian group and $B$ a skew brace. Given an extension $E$ of $B$ by $A$ and a normalised section $s\colon B\to E$,
there is what they call a good triplet
$(\nu,\mu,\sigma)$ of actions of $B$ over $A$. Writing $\iota:A\hookrightarrow E$ for the kernel inclusion,
these actions are given, for $b\in B$ and $a\in A$, by
\[
\begin{gathered}
\iota(\nu_b(a))=\lambda_{s(b)}(\iota(a)),\qquad
\iota(\mu_b(a))=-s(b)+\iota(a)+s(b),\\
\iota(\sigma_b(a))=s(b)^{-1}\circ\iota(a)\circ s(b).
\end{gathered}
\]
Here $\nu$ is a left action of $(B,\circ)$, while $\mu$ and
$\sigma$ are right actions of $(B,+)$ and $(B,\circ)$, respectively. The triplet $(\nu,\mu,\sigma)$ is independent of the choice of section~\cite[Proposition~3.4(1)]{MR4604853}. As in our description by actions in Proposition~\ref{prop:idem-split-extensions-actions}, each good triplet determines a unique split extension of $B$ by $A$ up to equivalence, given by the zero cocycle pair in~\cite[Theorems~3.3 and~3.6]{MR4604853}. In particular, to a good triplet of actions corresponds a brace $B$-module $T_{A,\rho}$ as in Definition~\ref{sbh:coefficients}.
For $(b,c)\in\Gamma_B=B_+\rtimes_\lambda B_\circ$, its
action on $A\oplus A$ is
\begin{equation}\label{eq:ny-action-matrix}
\rho_{(b,c)}=
\begin{pmatrix}
\mu_b^{-1}\nu_c &
(\mathrm{id}_A-\mu_b^{-1}\nu_b\sigma_b)\sigma_c^{-1}\\
0 & \sigma_c^{-1}
\end{pmatrix}.
\end{equation}
This is the action obtained by conjugating the kernel
$A\oplus A\subseteq\Gamma_E$ by $(s(b),s(c))$.
 
 Moreover, the section yields the maps
\begin{equation*}
 s(x)+s(y)=s(x+y)+\iota\beta(x,y),\qquad
 s(x)\circ s(y)=s(x\circ y)+\iota\tau(x,y).
\end{equation*}
In particular, $\beta$ is a $2$-cocycle of $(B,+)$ for the
right action $\mu$, and
$(x,y)\mapsto\nu_{x\circ y}^{-1}(\tau(x,y))$ is a $2$-cocycle
of $(B,\circ)$ for the right action $\sigma$.

These pairs of maps characterise extensions of $B$ by $A$. Hence Nishant and Yadav defined a $2$-cocycle to be a pair of normalised maps
$(\beta,\tau):B\times B\to A$ that verifies three conditions. First that $\beta$ and $(x,y)\mapsto\nu_{x\circ y}^{-1}(\tau(x,y))$ be group $2$-cocycles. These $2$-cocycles determine a group law $+$ and $\circ$, respectively, on the set $A\times B$. The third equation requires these group laws to satisfy the brace distributivity. Such pairs form an abelian group $Z^2_{NY}$ with coordinatewise addition.
The isomorphism classes of extensions are characterised by the coboundary subgroup $B^2_{NY}$ which consists of the pairs
\[
 \begin{aligned}
 \beta_\theta(x,y)
   &=\mu_y(\theta(x))+\theta(y)-\theta(x+y),\\
 \tau_\theta(x,y)
   &=\nu_x(\theta(y))-\theta(x\circ y)
     +\nu_{x\circ y}\sigma_y\nu_x^{-1}(\theta(x)),
 \end{aligned}
\]
for normalised maps $\theta:B\to A$. They define
$H^2_{NY}(B,A,\nu,\mu,\sigma)=Z^2_{NY}/B^2_{NY}$.
Its classes classify skew brace extensions with the fixed triplet up to isomorphisms
\cite[Theorem~3.6]{MR4604853}.

We will show that for a fixed triplet of actions, their second cohomology group is isomorphic to ours. We will proceed by showing that in both cases, the addition of 2-cocycles corresponds to a Baer sum on the corresponding extensions.

Recall that two group extensions $F_1,F_2$ of $G$ by the same
abelian $G$-module $A$ have Baer sum
\[
 F_1\boxplus F_2
 = (F_1\times_G F_2)/
 \{(\iota_1(a),\iota_2(-a)):a\in A\},
\]
where $F_1\times_G F_2$ denotes the canonical pullback. Equivalently,
the Baer sum is the pushout
\begin{equation*}
\begin{tikzcd}[column sep=4em,row sep=2.3em]
 A\oplus A \arrow[r,hook,"\iota"] \arrow[d,"+"'] &
 F_1\times_G F_2 \arrow[d,"q"]\\
 A \arrow[r,hook,"j"'] & F_1\boxplus F_2.
\end{tikzcd}
\end{equation*}
Under the usual group extension classification, Baer sum corresponds
to addition of cocycles \cite[Section~0 and the remark after
Theorem~3.17]{WebbCohomology}.

For two \emph{brace extensions}
$0\to A\xrightarrow{\iota_i}E_i\xrightarrow{\pi_i}B\to0$
inducing the fixed triplet $(\nu,\mu,\sigma)$, denote by $E_1\times_B E_2$ the pullback and put
\[
 \Delta_A^{-}=\{(\iota_1(a),\iota_2(-a)):a\in A\}.
\]
The common actions
$\mu$ and $\sigma$ make $\Delta_A^{-}$ normal in both underlying groups of
$E_1\times_B E_2$, and the common action $\nu$ makes it invariant under the action
$\lambda$. Thus $\Delta_A^{-}$ is an ideal. Following Bourn~\cite[Section~5]{BournBaerSums}, the Baer sum of these extensions
is given by
\[
 0\longrightarrow A\xrightarrow{\,j\,}
 E_1\boxplus E_2:=(E_1\times_B E_2)/\Delta_A^{-}
 \xrightarrow{\,\bar\pi\,}B\longrightarrow0,
\]
where $j(a)=[(\iota_1(a),0)]$ and
$\bar\pi([(x_1,x_2)])=\pi_1(x_1)=\pi_2(x_2)$.
The quotient map $q_E:E_1\times_B E_2\to E_1\boxplus E_2$ satisfies
$q_E(\iota_1(a_1),\iota_2(a_2))=j(a_1+a_2)$.
In fact, the following square is a pushout in the category of skew braces.
\begin{equation}\label{eq:brace-baer-pushout}
\begin{tikzcd}[column sep=4em,row sep=2.3em]
 A\oplus A \arrow[r,hook,"\iota_1\times\iota_2"] \arrow[d,"+"'] &
 E_1\times_B E_2 \arrow[d,"q_E"]\\
 A \arrow[r,hook,"j"'] & E_1\boxplus E_2.
\end{tikzcd}
\end{equation}

Let $s_1$ and $s_2$ be normalised sections for the extensions $E_1$ and $E_2$.
Since $q_E$ adds kernel coordinates, the section
$s(x)=q_E(s_1(x),s_2(x))$ of the extension $E_1\boxplus E_2$ has factor sets
$(\beta_1+\beta_2,\tau_1+\tau_2)$.
The addition of Nishant-Yadav cocycles therefore represents the Baer sum of skew braces.

\begin{samepage}
\begin{proposition}\label{prop:nishant-yadav-comparison}
With the notation above, there is a
canonical isomorphism of abelian groups
\begin{equation*}
 H^2(B,T_{A,\rho})
 \ \cong\ H^2_{NY}(B,A,\nu,\mu,\sigma),
\end{equation*}
where $\rho$ is the action given by
the matrix in~\eqref{eq:ny-action-matrix}.
\end{proposition}
\end{samepage}

\begin{proof}
Both extension classifications give a bijection by identifying
classes representing the same extension. It remains to show that
addition of our cocycles corresponds to the Baer sum of skew brace
extensions.

Let $E_1,E_2$ be skew brace extensions of $B$ by $A$ inducing the
fixed good triplet of actions. The associated extensions of section pairs are extensions of $B$ by $T_{A,\rho}$ and are represented by cocycles
$\gamma_1,\gamma_2\in Z^2(B,T_{A,\rho})$.
Since these are also group $2$-cocycles, the group Baer sum
$\Gamma_{E_1}\boxplus\Gamma_{E_2}$ corresponds to
$\gamma_1+\gamma_2$. The pullback $\Gamma_{E_1}\times_{\Gamma_B}\Gamma_{E_2}$ is a section
pair with the coordinatewise idempotents, which preserve the anti-diagonal
and thus descend to $\Gamma_{E_1}\boxplus\Gamma_{E_2}$.

The canonical group isomorphism
\[
\begin{gathered}
 \Gamma_{E_1}\times_{\Gamma_B}\Gamma_{E_2}
 \xrightarrow{\sim}\Gamma_{E_1\times_B E_2},\\
\bigl((a_1,x_1),(a_2,x_2)\bigr)
 \longmapsto \bigl((a_1,a_2),(x_1,x_2)\bigr)
\end{gathered}
\]
commutes with the idempotents and carries the
anti-diagonal copy of $\Gamma_A$ onto $\Gamma_{\Delta_A^-}$.
It therefore induces an isomorphism of extensions
$
  \Gamma_{E_1} \boxplus \Gamma_{E_2}
  \cong \Gamma_{E_1 \boxplus E_2}$. Thus the class of $E_1\boxplus E_2$ corresponds to
$\gamma_1+\gamma_2$.
\end{proof}
\subsection{Diagonal homology and cohomology}\label{subsec:diagonal-coefficients}
In this subsection we fix a section pair of groups $B=(\Gamma,\xi,\zeta)$. Write $N=\Ker(\xi)$ and $H=\im(\xi)$. We saw in Remark~\ref{rem:module-literature-comparison} how to embed the $\Gamma$-modules $M$ in the $B$-modules by forcing the actions of $e$ and $f$ to be zero on $M$. They can also be embedded in the brace and cobrace modules as what we call diagonal modules.
\begin{definition}\label{def:diagonal-coefficients}
Let $M$ be a left $\Gamma$-module. The diagonal brace $B$-module over $M$ is $T_{M,\rho}$ with
\begin{equation*}
 \rho_\gamma(a,b)=(\gamma\cdot a,\zeta(\gamma)\cdot b).
\end{equation*}
The diagonal cobrace $B$-module over $M$ is $W_{M,\tau}$ with
\begin{equation*}
 \tau_\gamma(a,b)=(\gamma^{-1}\cdot a,\zeta(\gamma)^{-1}\cdot b).
\end{equation*}
\end{definition}
\begin{notation}
For a left $\Gamma$-module $M$ and $n\geq0$, write
\[
 H^n_\mathrm{b}(B,M)=H^n(B,T_{M,\rho}),\qquad H_n^\mathrm{b}(B,M)=H_n(B,W_{M,\tau}).
\]
We call these groups the diagonal cohomology and diagonal homology of $B$ with coefficients in $M$, respectively.
We use the same convention for cochains, chains, coboundaries and boundaries.
\[
\begin{aligned}
 C^n_{\br}(B,M)&=C^n(B,T_{M,\rho}), & C_n^{\br}(B,M)&=C_n(B,W_{M,\tau}),\\
 B^n_{\br}(B,M)&=B^n(B,T_{M,\rho}), & B_n^{\br}(B,M)&=B_n(B,W_{M,\tau}).
\end{aligned}
\]
\end{notation}
We will show that the diagonal (co)homology of a section pair of groups can be identified with the Takasu relative (co)homology. Classical references are~\cite{MR110742} and~\cite{MR509165}. 

For a subgroup $K\leq G$ and a left $G$-module $M$, restriction gives the cochain map
\[
 \operatorname{res}:C^\bullet(G,M)
       \longrightarrow C^\bullet(K,M),\qquad
 c\longmapsto c|_{K^n}.
\]

The cochain complex $C^\bullet(G,K,M)
   =\ker\!\left(C^\bullet(G,M)
          \xrightarrow{\operatorname{res}}C^\bullet(K,M)\right)$ computes the relative group cohomology
\begin{equation*}\label{diag:relative-kernel}
H^n(G,K,M)\cong H^n\!\left(C^\bullet(G,K,M)\right).
\end{equation*}

For a right $G$-module $V$, inclusion of the tuples from $K$ gives an
injective chain map $C_\bullet(K,V)\to C_\bullet(G,V)$.
We have
\begin{equation*}
 C_\bullet(G,K,V)
   =C_\bullet(G,V)/C_\bullet(K,V),\qquad
 H_n(G,K,V)=H_n\!\left(C_\bullet(G,K,V)\right).
\end{equation*}
Again the action on $K$ is restricted from $G$.
Both relative (co)homology groups vanish in degree zero.

\begin{thm}\label{diag:relative}
For every left $\Gamma$-module $M$ and every $n\geq0$, there are natural isomorphisms
\[
 H^n_{\mathrm{b}}(B,M)\cong H^n(\Gamma,H,M),
 \qquad
 H_n^{\mathrm{b}}(B,M)
       \cong H_n(\Gamma,H,M).
\]
In the homological isomorphism, $M$ has the right $\Gamma$-action
given by $m \cdot g = g^{-1} \cdot m$.
\end{thm}

\begin{proof}
We start by showing the cohomology statement.
For an $n$-cochain $w$, write $\xi^*w=w\circ\xi^{\times n}$
and $\zeta^*w=w\circ\zeta^{\times n}$. Let $F\in C^n_{\br}(B,M)$ and write $(u,v)$ for its coordinates in $M\oplus M$.
$F$ being a cochain is equivalent to
\[
 F\circ\xi^{\times n}=eF,\qquad
 F\circ\zeta^{\times n}=fF.
\]
This gives
\[
 \xi^*u=0,\qquad \xi^*v=v,\qquad
 \zeta^*u=v,\qquad \zeta^*v=v.
\]
Thus $v$ is determined by $u$. Since $\xi$ is a retraction onto $H$, $\xi^*u=0$ if and only if $u|_{H^n}=0$.

Therefore, the mutually inverse maps are
\begin{equation}\label{diag:direct-kernel}
 C^n_{\br}(B,M)
 \ \underset{u\mapsto(u,\zeta^*u)}
          {\overset{(u,v)\mapsto u}{\rightleftarrows}}\
 C^n(\Gamma,H,M).
\end{equation}

By the definition of the diagonal action, these maps commute with the differentials.
Hence \eqref{diag:direct-kernel} is an isomorphism of
cochain complexes.

\smallskip
For homology, write $\boldsymbol\gamma=(\gamma_1,\ldots,\gamma_n)$ and
$[\boldsymbol\gamma]=[\gamma_1|\cdots|\gamma_n]$.
In the tensor product over $\Lambda_B$, the identity
$(b,0)f=(0,b)$ gives
\[
 (a,b)\otimes [\boldsymbol\gamma]=(a,0)\otimes[\boldsymbol\gamma]+(b,0)\otimes[\zeta\boldsymbol\gamma].
\]
Moreover, the identity $(a,0)e=(0,0)$ yields $(a,0)\otimes[\xi\boldsymbol\gamma]=0.$
Since the tuples $\xi\boldsymbol\gamma$ run through the
tuples in $H$, these are precisely the chains
that vanish in relative homology.

For $n\geq 1$, define
\begin{equation*}
 \begin{split}
 \Phi_n:C_n^{\br}(B,M)&\longrightarrow C_n(\Gamma,H,M),\\
 (a,b)\otimes[\boldsymbol\gamma]
   &\longmapsto
    \overline{\,a[\boldsymbol\gamma]
                  +b[\zeta\boldsymbol\gamma]\,}.
 \end{split}
\end{equation*}
The overline denotes the class modulo $C_n(H,M)$.
Group balancing is respected so $\Phi_n$ is well-defined and it commutes with the differentials.

Its inverse is
\[
 \overline{a[\boldsymbol\gamma]}
       \longmapsto(a,0)\otimes[\boldsymbol\gamma].
\]

In degree zero the cochain conditions force $u=v=0$ and
on chains, $\xi[]=[]$ and the $e$-relation kills the
first coordinate, hence also the second. The cochain and chain isomorphisms restrict to
\[
 B^n_{\br}(B,M)\cong B^n(\Gamma,H,M),\qquad
 B_n^{\br}(B,M)\cong B_n(\Gamma,H,M).
\]
The isomorphisms are natural in $M$ and in morphisms
of section pairs.
\end{proof}
\begin{remark}\label{rem:split-relative-cohomology}
If $\ker\xi$ acts trivially on $M$, the $\Gamma$-action factors through the retraction $\xi\colon\Gamma\to H$. Since $\xi|_H=\mathrm{id}_H$, the long exact homology and cohomology sequences of the pair $(\Gamma,H)$ split in each degree. Hence Theorem~\ref{diag:relative} gives, for every $n\geq 0$,
\[
 H_n^{\br}(B,M)\cong\ker\bigl(H_n(\xi)\bigr),\qquad H^n_{\br}(B,M)\cong\ker\bigl(H^n(\xi)\bigr),
\]
where $H_n(\xi)$ and $H^n(\xi)$ are the maps induced by $\xi\colon\Gamma\to\Gamma$.
\end{remark}
We conclude this subsection by showing that the cohomology of a skew brace with diagonal coefficient can be computed through a bi-complex. Let $G=K\rtimes Q$ be a semidirect product and let $M$ be a left $G$-module. Write ${}^t k=tkt^{-1}$.
The conjugation action of $Q$ on $K$ and the
$G$-action on $M$ give a $Q$-action on $C^q(K,M)$ by
\[
 (t\cdot f)(k_1,\ldots,k_q)
 =t\cdot f\bigl({}^{t^{-1}}k_1,\ldots,{}^{t^{-1}}k_q\bigr).
\]
We have
$d_K(t\cdot f)=t\cdot d_Kf$ and
\[
 C^q(K,\{1\},M)=\begin{cases}
  0,&q=0,\\
  C^q(K,M),&q>0.
 \end{cases}
\]
Form the first-quadrant double complex
\[
 K_{\mathrm{rel}}^{p,q}
 =C^p\bigl(Q,C^q(K,\{1\},M)\bigr),\qquad p,q\geq0.
\]
Let $f\in K_{\mathrm{rel}}^{p,q}$ with $q>0$. The horizontal differential $d_Q f\in K_{\mathrm{rel}}^{p+1,q}$ is the group differential in the $Q$-variables with the above action on $C^q(K,M)$. For $\mathbf k=(k_1,\ldots,k_q)$,
\[
\begin{aligned}
 (d_Q f)(t_1,\ldots,t_{p+1})(\mathbf k)
 ={}& t_1\cdot f(t_2,\ldots,t_{p+1})
       ({}^{t_1^{-1}}k_1,\ldots,{}^{t_1^{-1}}k_q)\\
 &+\sum_{i=1}^{p}(-1)^i f(t_1,\ldots,t_it_{i+1},\ldots,t_{p+1})(\mathbf k)\\
 &+(-1)^{p+1}f(t_1,\ldots,t_p)(\mathbf k).
\end{aligned}
\]
The vertical differential $d_K f\in K_{\mathrm{rel}}^{p,q+1}$ fixes $\mathbf t=(t_1,\ldots,t_p)$ and applies the group differential to $f(\mathbf t)\in C^q(K,M)$ as follows.
\[
\begin{aligned}
 (d_K f)(\mathbf t)(k_1,\ldots,k_{q+1})
 ={}& k_1\cdot f(\mathbf t)(k_2,\ldots,k_{q+1})\\
 &+\sum_{j=1}^{q}(-1)^j f(\mathbf t)(k_1,\ldots,k_jk_{j+1},\ldots,k_{q+1})\\
 &+(-1)^{q+1}f(\mathbf t)(k_1,\ldots,k_q).
\end{aligned}
\]
For a total $n$-cochain $F=\sum_{p+q=n}f^{p,q}$, the total differential is
\[
 DF=\sum_{p+q=n}\bigl(d_Q f^{p,q}+(-1)^p d_K f^{p,q}\bigr).
\]
The degree-$n$ term of the total complex is
\[
 (\Tot K_{\mathrm{rel}})^n
 =\bigoplus_{\substack{p+q=n\\q>0}}C^p\bigl(Q,C^q(K,M)\bigr).
\]

\begin{thm}\label{thm:total-complex}
For every $n\geq0$, there is an isomorphism, natural in $M$,
\[
 H^n\bigl(G,Q,M\bigr)
 \cong H^n\bigl(\Tot K_{\mathrm{rel}}\bigr).
\]
\end{thm}
\begin{proof}
For $q\geq 1$, our term $K_{\mathrm{rel}}^{p,q}$ is the term of
bidegree $(q-1,p)$ in the double complex following~(4)
in~\cite{CegarraGarciaOrtega}, with $Q$ acting on $K$ by conjugation.
With this indexing, the isomorphism for $n\geq 1$ follows from the
equivalence of (7) and (12) in their Theorem~2.6.
Both sides vanish in degree zero.
\end{proof}

In particular, for a section pair $B=(\Gamma,\xi,\zeta)$, take
$G=\Gamma$, $K=N=\ker\xi$ and $Q=H=\im\xi$, so that
$\Gamma=N\rtimes_\lambda H$, where $\lambda$ is the action of $H$
on $N$ by conjugation. By Theorem~\ref{diag:relative}, the
same total complex computes $H^n_{\mathrm b}(B,M)$ for every
$\Gamma$-module $M$.

\subsection{The Hopf formula and universal central extensions}
\label{subsec:hopf-universal}
\label{subsec:diagonal-five-term}
We first recall the group-theoretic Lyndon--Hochschild--Serre
five-term exact sequences \cite[6.8.3]{MR1269324}.
For an extension of groups
\[
 \mathfrak e:\quad 0\longrightarrow N\xrightarrow{i}G\xrightarrow{q}Q\longrightarrow0,
\]
there are natural exact sequences
\begin{equation}\label{eq:group-five-homology}
\begin{tikzcd}[ampersand replacement=\&]
 H_2(G,\Z) \& H_2(Q,\Z) \& {N/[N,G]} \\
 \& H_1(G,\Z) \& H_1(Q,\Z) \& 0.
 \arrow["\mathrm{coinf}", from=1-1, to=1-2]
 \arrow["\partial_{\mathfrak e}", from=1-2, to=1-3]
 \arrow["\mathrm{cores}"{description}, curve={height=6pt}, from=1-3, to=2-2]
 \arrow["\mathrm{coinf}"', from=2-2, to=2-3]
 \arrow[from=2-3, to=2-4]
\end{tikzcd}
\end{equation}
and
\begin{equation}\label{eq:group-five-cohomology}
\begin{tikzcd}[ampersand replacement=\&]
 0 \& H^1(Q,A) \& H^1(G,A) \& {\Hom(N/[N,G],A)} \\
   \& \& H^2(Q,A) \& H^2(G,A)
 \arrow[from=1-1, to=1-2]
 \arrow["\Inf", from=1-2, to=1-3]
 \arrow["\Res", from=1-3, to=1-4]
 \arrow["{\tau_{\mathfrak e,A}}", bend right=10, from=1-4, to=2-3]
 \arrow["\Inf"', from=2-3, to=2-4]
\end{tikzcd}
\end{equation}
for every abelian group $A$.

The maps $\mathrm{coinf}$ and $\Inf$ are induced by $q$, and $\mathrm{cores}$ and $\Res$ by $i$.
In degree one we use $H_1(G,\Z)=G/[G,G]$ and $H^1(G,A)=\Hom(G,A)$.

The two remaining arrows, $\partial$ and $\tau_{\mathfrak e,A}$, are called
\emph{transgression maps}. They can be described explicitly as follows.
Choose a 2-cocycle $ c$ of the central extension
\[
 0\longrightarrow N/[N,G]\longrightarrow G/[N,G]
 \longrightarrow Q\longrightarrow0.
\]
Writing $N/[N,G]$ additively, define
\[
 \tau_{\mathfrak e,A}(\chi)=[\chi\circ c],\qquad
 \chi\in\Hom(N/[N,G],A),
\]
and, for a $2$-cycle
$z=\sum_{x,y}a_{x,y}[x|y]$ of $Q$,
\[
 \partial([z])=\sum_{x,y}a_{x,y}c(x,y)\in N/[N,G].
\]

 For extensions of skew braces, the homological and cohomological five-term exact sequences follow from the semi-abelian theory~\cite[Theorems~5.4 and~5.9]{GranVanDerLinden2008}. The homological sequence of Everaert and Van der Linden~\cite{EveraertVanDerLinden2004} is applied to skew braces in~\cite[\S6]{MR4957731}. Here we describe both sequences explicitly with trivial coefficients by restricting the five-term sequences of the ambient groups. For an ideal $K$ of a skew brace $E$, let $[K,E]_{\Ab}$ be
 the additive subgroup generated by the set
\begin{equation*}
 \{ [k,x]_+,\ k*x=\lambda_k(x)-x,\ [k,x]_\circ:
                   k\in K,\ x\in E\},
\end{equation*}
where $[k,x]_+$ is the commutator with respect to the additive group and $[k,x]_\circ$ is the one with respect to the multiplicative group.
By \cite[Propositions~5.3--5.5]{MR4957731} this is an
ideal.
We write $E'=[E,E]_{\Ab}$ and $E_{\ab}=E/E'$. An extension with kernel
$K$ is \emph{central} precisely when
\[
 K\subseteq Z(E)
 =\{k\in E:k+x=x+k=k\circ x=x\circ k\text{ for all }x\in E\},
\]
or equivalently $[K,E]_{\Ab}=0$.
\begin{lemma}
The idempotent $\xi_K$ induces an idempotent endomorphism $\overline\xi_K\in \End(\Gamma_K/[\Gamma_K,\Gamma_E])$.
The embedding $k\mapsto(k,0)$ induces an isomorphism
\begin{equation}\label{eq:five-relative-abelianisation}
 \begin{aligned}
 K/[K,E]_{\Ab}&\xrightarrow{\ \sim\ }\ker\overline\xi_K,\qquad
 k+[K,E]_{\Ab}\longmapsto(k,0)[\Gamma_K,\Gamma_E].
 \end{aligned}
\end{equation}
\end{lemma}
\begin{proof}
Every element of $\ker\overline\xi_K$ has a representative
$(k,0)$. To see that two such representatives agree precisely modulo
$[K,E]_{\Ab}$,
identify $\ker \xi_K$ with $\{(k,0):k\in K\}\subseteq\Gamma_E$.
It is left to show that
\[
 \ker\xi_K\cap [\Gamma_K,\Gamma_E]=[K,E]_{\Ab}.
\]
For $k\in K$ and $x\in E$, the identities
\[
 \begin{aligned}
 ([k,x]_+,0)&=[(k,0),(x,0)],\qquad
 (k*x,0)=[(0,k),(x,0)],\\
 ([k,x]_\circ,0)&=[(k,k),(x,x)]\,[(0,k),(0,x)]^{-1}
 \end{aligned}
\]
show that every generator of $[K,E]_{\Ab}$ lies in $[\Gamma_K,\Gamma_E]$.
 
 Conversely, the group $\Gamma_{K/[K,E]_{\Ab}}$ is the image of $\Gamma_K$ under the canonical map
$\pi\colon \Gamma_E\to\Gamma_{E/[K,E]_{\Ab}}$ and is central in $\Gamma_{E/[K,E]_{\Ab}}$. Hence $\pi$
kills $[\Gamma_K,\Gamma_E]$ and since its restriction to $\ker \xi_K$ has kernel
$[K,E]_{\Ab}$, it proves the reverse inclusion.
\end{proof}

Let
$
 0\longrightarrow K\longrightarrow E\longrightarrow B\longrightarrow0$
be an extension of skew braces. It yields an extension of the ambient groups.
Fix an abelian group $A$ regarded as a trivial $\Gamma_B$-module. 
By naturality of the group five-term sequences
\eqref{eq:group-five-homology} and \eqref{eq:group-five-cohomology},
the idempotent endomorphism $(\xi_K,\xi_E,\xi_B)$ of the 
ambient groups extension induces an idempotent endomorphism of each
associated five-term exact sequence.
For $X=E,B$ and $n=1,2$,
Remark~\ref{rem:split-relative-cohomology} identifies their kernels as
\[
 \begin{aligned}
 H_n^{\br}(X,\Z)
 &\cong\ker\!\left(H_n(\xi_X):H_n(\Gamma_X,\Z)
                  \longrightarrow H_n(\Gamma_X,\Z)\right),\\
 H^n_{\br}(X,A)
 &\cong\ker\!\left(H^n(\xi_X):H^n(\Gamma_X,A)
                  \longrightarrow H^n(\Gamma_X,A)\right).
 \end{aligned}
\]
At the middle homology term, the induced endomorphism is
$\overline\xi_K$ and we have seen that $\ker\overline\xi_K\cong K/[K,E]_{\Ab}$. At the middle cohomology term, it is the endomorphism
of $\Hom(\Gamma_K/[\Gamma_K,\Gamma_E],A)$ given by
\[
 \overline\xi_K^{\,*}(\chi)=\chi\circ\overline\xi_K.
\]
The kernel of $\overline\xi_K^{\,*}$ consists of the homomorphisms
vanishing on $\im\overline\xi_K$. Since $\overline\xi_K$ is
idempotent, 
\eqref{eq:five-relative-abelianisation} yields $\Gamma_K/[\Gamma_K,\Gamma_E]\cong K/[K,E]_{\Ab}\oplus \im(\overline\xi_K)$. Hence,
\[
\ker(\overline\xi_K^{\,*})\cong\Hom(K/[K,E]_{\Ab},A).
\]
Similarly, taking $K=E=X$ in \eqref{eq:five-relative-abelianisation} and using the identifications $H_1(\Gamma_X,\Z)\cong(\Gamma_X)_{\ab}$ and 
$H^1(\Gamma_X,A)=\Hom((\Gamma_X)_{\ab},A)$, we obtain
\[H_1^{\br}(X,\Z) \cong X_{\ab}\qquad \text{and}\qquad
 H^1_{\br}(X,A)\cong\Hom(X_{\ab},A).
\]

Restricting the arrows of the group five-term sequences to these
kernels yields the following Theorem.

\begin{thm}\label{thm:diagonal-five-term}
Given an extension of skew braces \[\mathfrak e:\quad0\longrightarrow K\longrightarrow E\longrightarrow B\longrightarrow0,\]
there are natural exact sequences
\begin{equation}\label{eq:five-homology}
 H_2^{\br}(E,\Z)\longrightarrow H_2^{\br}(B,\Z)
 \xrightarrow{\partial_{\mathfrak e}}K/[K,E]_{\Ab}
 \longrightarrow E_{\ab}\longrightarrow B_{\ab}\longrightarrow0
\end{equation}
and, for every abelian group $A$,
\begin{multline}\label{eq:five-cohomology}
 0\longrightarrow\Hom(B_{\ab},A)
 \xrightarrow{\Inf}\Hom(E_{\ab},A)
 \xrightarrow{\Res}\Hom(K/[K,E]_{\Ab},A)\\
 \xrightarrow{\tau_{\mathfrak e,A}}H^2_{\br}(B,A)
 \xrightarrow{\Inf}H^2_{\br}(E,A).
\end{multline}

\end{thm}

\begin{proof}
By construction, the kernel sequences
\eqref{eq:five-homology} and \eqref{eq:five-cohomology} are direct
summands of exact sequences and are therefore exact.
Naturality in morphisms of brace extensions follows from that of
the group five-term sequences.
\end{proof}

Here the identification \eqref{eq:five-relative-abelianisation} gives both transgressions as restrictions of the group transgressions.
For central extensions of skew braces, the cohomological sequence was proved in~\cite[Theorem~1.40]{MR4697968}.
\begin{remark}\label{rem:five-inflation-restriction}
Inflation and restriction in degree two correspond to pullbacks of
central extensions, as in the classical group case
\cite[Exercise~6.6.4]{MR1269324}.
For the extension
$0\longrightarrow K\xrightarrow{i}E\xrightarrow{p}B\longrightarrow0,$ inflation sends the class of a central extension
$0\to A\xrightarrow{j}C\xrightarrow{q}B\to0$ to the class of its
pullback along $p$
\[
 0\longrightarrow A\xrightarrow{a\mapsto(0,j(a))}E\times_B C
 \longrightarrow E\longrightarrow0.
\]

Similarly, restriction in degree two along $i$ sends the class of a central extension
$0\to A\xrightarrow{\ell}D\xrightarrow{r}E\to0$ to the class of its
pullback along $i$
\[
 0\longrightarrow A\xrightarrow{a\mapsto(0,\ell(a))}K\times_E D
 \xrightarrow{\operatorname{pr}_K}K\longrightarrow0.
\]
\end{remark}

\begin{corollary}\label{thm:five-hopf}
Let $\mathfrak p:0\to J\to F\to B\to0$ be a free presentation of a skew brace $B$.
The transgression $\partial_{\mathfrak p}$ induces a natural isomorphism
\[
 H_2^{\br}(B,\Z)\ \cong\ \frac{J\cap F'}{[J,F]_{\Ab}}.
\]
\end{corollary}
\begin{proof}
Every central extension of $F$ splits by freeness, so
$H^2_{\br}(F,\QQ/\Z)=0$ by Corollary~\ref{cor:extensions-cohomology-classification}.
With trivial $\Gamma_F$-action, evaluation on the standard basis identifies
$\Hom_{\Z}(W_{\Z},\QQ/\Z)$ with $T_{\QQ/\Z}$. Theorem~\ref{thm:uct} therefore gives
$\Hom(H_2^{\br}(F,\Z),\QQ/\Z)=0$. Since $\QQ/\Z$ is a cogenerator, $H_2^{\br}(F,\Z)=0$.
Exactness of \eqref{eq:five-homology} now identifies $H_2^{\br}(B,\Z)$ via $\partial_{\mathfrak p}$
with the kernel of $J/[J,F]_{\Ab}\to F_{\ab}$, namely $(J\cap F')/[J,F]_{\Ab}$.
This identification is natural by Theorem~\ref{thm:diagonal-five-term}.
\end{proof}

\begin{remark}
The Hopf formula~\cite[Theorem~5.4]{GranVanDerLinden2008} identifies the same quotient with $\mathsf{H}_2(B,\ab)$, the second homology group of $B$ with coefficients in the abelianisation functor~\cite[\S6]{MR4957731}.
Hence $H_2^{\br}(B,\Z)\cong\mathsf{H}_2(B,\ab)$ naturally in $B$.
\end{remark}

\begin{definition}
A central extension $u:U\to B$ is \emph{universal} if every central extension
$p:E\to B$ admits a unique morphism $f:U\to E$ with $p\circ f=u$.
A skew brace $B$ is \emph{perfect} if $B_{\ab}=0$.
\end{definition}

\begin{lemma}\label{lem:five-central-factors}
Let $p:E\to B$ be central with kernel $A$.
If $X$ is a subbrace of $E$ and $E=A+X$, then $E'=X'$.
Also, if $f,g:Y\to E$ satisfy $pf=pg$, their difference is a unique
skew-brace morphism $d:Y\to A$ such that $d(y)=-g(y)+f(y)$.
In particular, $f=g$ if $Y$ is perfect.
\end{lemma}
\begin{proof}
For $a,b\in A$ and $x,y\in X$, centrality gives
\[
 [a+x,b+y]_+=[x,y]_+,\qquad
 (a+x)*(b+y)=x*y,\qquad
 [a+x,b+y]_\circ=[x,y]_\circ.
\]
The generators of the derived ideals give $E'=X'$.
For the second assertion let $d(y)=-g(y)+f(y)\in A$. Because $A$ is
central in both group laws and $f(y)=g(y)+d(y)=g(y)\circ d(y)$, we obtain
\[
 d(y+z)=d(y)+d(z),\qquad d(y\circ z)=d(y)+d(z).
\]
Thus $d$ is a morphism to the trivial brace $A$ and factors
through $Y_{\ab}$.
\end{proof}

\begin{thm}\label{thm:five-universal}
A skew brace $B$ admits a universal central extension if and only if it
is perfect. For perfect $B$ and a free presentation as in
Corollary~\ref{thm:five-hopf},  the extension
\begin{equation}\label{eq:five-universal}
 0\longrightarrow H_2^{\br}(B,\Z)\xrightarrow{\iota}
 U_B:=\frac{F'}{[J,F]_{\Ab}}
 \overset{u_B}{\longrightarrow}B\longrightarrow0
\end{equation}
is universal, and $U_B$ is perfect.
\end{thm}
\begin{proof}
If $u:U\to B$ is universal, the two morphisms
\[
 U\longrightarrow U_{\ab}\times B,\qquad
 x\longmapsto(0,u(x)),\quad x\longmapsto(\bar x,u(x))
\]
are morphisms of central extensions. Uniqueness forces
$U_{\ab}=0$, hence also $B_{\ab}=0$.

Conversely, suppose $B$ is perfect. The extension
$F/[J,F]_{\Ab}\to B$ is central, with kernel $J/[J,F]_{\Ab}$,
and
\[
 \bigl(F/[J,F]_{\Ab}\bigr)'
 =F'/[J,F]_{\Ab}=U_B
\]
maps onto $B'=B$. Hence
$
 F/[J,F]_{\Ab}=J/[J,F]_{\Ab}+U_B,
$
and Lemma~\ref{lem:five-central-factors} gives
\[
 U_B=\bigl(F/[J,F]_{\Ab}\bigr)'=(U_B)'.
\]
The restriction $u_B\colon U_B\to B$ is central, with kernel
$(J\cap F')/[J,F]_{\Ab}\cong H_2^{\br}(B,\Z)$.
For any central extension $p:E\to B$, freeness gives a lift $F\to E$
of $F\to B$. Since $J$ maps into $\ker p$, the ideal
$[J,F]_{\Ab}$ maps to zero.
The induced map $F/[J,F]_{\Ab}\to E$ restricts to a morphism
$U_B\to E$ over $B$.
It is unique by Lemma~\ref{lem:five-central-factors}, since $U_B$ is
perfect. This proves the universal property.
\end{proof}

\begin{remark}\label{rem:five-perfect-cohomology}
Let $B$ be perfect, and  write $\mathfrak u_B$ for the universal extension
\eqref{eq:five-universal}. For every abelian group $A$,
the transgression
\begin{equation}\label{eq:five-perfect-cohomology}
 \tau_{\mathfrak u_B,A}\colon\Hom(H_2^{\br}(B,\Z),A)\xrightarrow{\ }H^2_{\br}(B,A)
\end{equation}
is an isomorphism.
Indeed, since $U_B$ is perfect, the term
$\Hom((U_B)_{\ab},A)$ vanishes. Moreover, every central extension
$p:E\to B$ admits a morphism $U_B\to E$ over $B$, so its pullback
along $u_B$ splits. 
Hence, by Remark~\ref{rem:five-inflation-restriction}, inflation
$H^2_{\br}(B,A)\to H^2_{\br}(U_B,A)$ is zero.
Exactness therefore makes $\tau_{\mathfrak u_B,A}$ an isomorphism.

Its homological transgression is
$\partial_{\mathfrak u_B}=\operatorname{id}_{H_2^{\br}(B,\Z)}$.
Indeed, the map $\iota$ in
\eqref{eq:five-universal} is the transgression for the central
extension $F/[J,F]_{\Ab}\to B$.
Let $h:U_B\hookrightarrow F/[J,F]_{\Ab}$ be the inclusion.
Naturality of \eqref{eq:five-homology} gives the commutative diagram
\[
\begin{tikzcd}[column sep=small,row sep=large]
 H_2^{\br}(U_B,\Z)\arrow[r]\arrow[d,"h_*"']
 & H_2^{\br}(B,\Z)\arrow[r,"\partial_{\mathfrak u_B}"]\arrow[d,equal]
 & H_2^{\br}(B,\Z)\arrow[r]\arrow[d,"\iota"]
 & 0\arrow[r]\arrow[d,"0"]
 & 0\arrow[r]\arrow[d,equal]
 & 0\arrow[d,equal]\\
 H_2^{\br}(F/[J,F]_{\Ab},\Z)\arrow[r]
 & H_2^{\br}(B,\Z)\arrow[r,"\iota"']
 & J/[J,F]_{\Ab}\arrow[r]
 & F_{\ab}\arrow[r]
 & 0\arrow[r]
 & 0
\end{tikzcd}
\]
Here we used $(U_B)_{\ab}=B_{\ab}=0$ and
$\bigl(F/[J,F]_{\Ab}\bigr)_{\ab}\cong F_{\ab}$.
The middle square gives $\iota\partial_{\mathfrak u_B}=\iota$ which proves the identity.

Let $\mathfrak e:0\to A\xrightarrow{i}E\xrightarrow{p}B\to0$
be a central extension, and let $f_{\mathfrak e}:U_B\to E$ be the
universal map.
Naturality of \eqref{eq:five-homology} and the identity
$\partial_{\mathfrak u_B}=\operatorname{id}$ identify the map on kernels
$H_2^{\br}(B,\Z)\to A$ induced by $f_{\mathfrak e}$ with
$\partial_{\mathfrak e}$.
That is
$
 i\partial_{\mathfrak e}=f_{\mathfrak e}\iota.
$

\end{remark}
\begin{definition}
   A central extension $0\to A\xrightarrow{i}E\to B\to0$
is called \emph{stem} if $i(A)\subseteq E'$. 
\end{definition}

\begin{proposition}\label{prop:five-kernel-criterion}
Let $\mathfrak e:0\to A\xrightarrow{i}E\xrightarrow{p}B\to0$
be a central extension. The following are equivalent:
\begin{enumerate}
 \item $\mathfrak e$ is stem.
 \item $\partial_{\mathfrak e}$ is surjective.
 \item $\tau_{\mathfrak e,\mathbb C^\times}$ is injective.
\end{enumerate}
If $B$ is perfect, the following are equivalent:
\begin{enumerate}
 \item $\mathfrak e$ is universal.
 \item $\partial_{\mathfrak e}$ is an isomorphism.
 \item $\tau_{\mathfrak e,\mathbb C^\times}$ is an isomorphism.
\end{enumerate}
\end{proposition}
\begin{proof}
Exactness of \eqref{eq:five-homology} gives
$
 \operatorname{im}(\partial_{\mathfrak e})=i^{-1}(E').
$
Thus $\partial_{\mathfrak e}$ is surjective if and only if
$i(A)\subseteq E'$, which is the stem condition.

Let $\bar i:A\to E_{\ab}$ be the map induced by $i$.
Since $\mathbb C^\times$ is a cogenerator of abelian groups, the image of the precomposition by $\bar i$ is zero if and only if $\bar i=0$. This is the restriction map in \eqref{eq:five-cohomology}, with coefficients
$\mathbb C^\times$, so its image is
$
 \ker(\tau_{\mathfrak e,\mathbb C^\times}).$ Thus $\tau_{\mathfrak e,\mathbb C^\times}$ is injective if and only if $\mathfrak e$ is stem.

Suppose now that $B$ is perfect, and let
$f_{\mathfrak e}:U_B\to E$ be the universal morphism.
By Remark~\ref{rem:five-perfect-cohomology}, the map induced by
$f_{\mathfrak e}$ on kernels is precisely $\partial_{\mathfrak e}$.
If $\partial_{\mathfrak e}$ is an isomorphism, the morphism
$f_{\mathfrak e}$ is an isomorphism by the short five lemma, so
$\mathfrak e$ is universal. Conversely, two universal extensions admit
unique mutually inverse morphisms over $B$, so their induced kernel
map is an isomorphism.

Naturality of \eqref{eq:five-cohomology} for $f_{\mathfrak e}$,
with coefficients $\mathbb C^\times$, gives
\[
 \tau_{\mathfrak e,\mathbb C^\times}
 =\tau_{\mathfrak u_B,\mathbb C^\times}\circ(\partial_{\mathfrak e})^*
 \quad\text{with}\quad
 (\partial_{\mathfrak e})^*(\chi)=\chi\circ\partial_{\mathfrak e}.
\]
By Remark~\ref{rem:five-perfect-cohomology}, $\tau_{\mathfrak u_B,\mathbb C^\times}$
is an isomorphism. Since $\mathbb C^\times$ is an injective cogenerator
of abelian groups, $(\partial_{\mathfrak e})^*$ is an isomorphism
if and only if $\partial_{\mathfrak e}$ is.
Thus $\tau_{\mathfrak e,\mathbb C^\times}$ is an isomorphism if and only if
$\mathfrak e$ is universal.
\end{proof}
\begin{remark}
In particular, for perfect $B$, the identity extension of $B$ is universal
if and only if $H_2^{\br}(B,\Z)=0$.
Equivalently, every central extension $p:E\to B$ admits a unique
splitting $s:B\to E$.
\end{remark}

For finite $B$, the Schur multiplier is
$M_{\br}(B)=H^2_{\br}(B,\mathbb C^\times)$
\cite[Definition~2.1]{MR4697968}. Divisibility of
$\mathbb C^\times$ and Theorem~\ref{thm:uct} give the
isomorphism
\begin{equation}\label{eq:five-schur-duality}
 M_{\br}(B)\cong
 \Hom\bigl(H_2^{\br}(B,\Z),\mathbb C^\times\bigr).
\end{equation}
Since $\Gamma_B$ is finite, $H_2(\Gamma_B,\Z)$ is finite.
By Remark~\ref{rem:split-relative-cohomology},
$H_2^{\br}(B,\Z)$ is a direct summand of $H_2(\Gamma_B,\Z)$
and is therefore finite. Thus it is also \emph{noncanonically}
isomorphic to $M_{\br}(B)$.
\begin{definition}[{\cite[Definition~3.1]{MR4697968}}]
A \emph{Schur cover} of a finite skew brace $B$ is a stem central
extension whose kernel is isomorphic to $M_{\br}(B)$.
\end{definition}

\begin{corollary}\label{cor:five-schur-universal}
Let $B$ be finite. A central extension of $B$ is universal if and only if it is a Schur cover and $B$ is perfect.
\end{corollary}
\begin{proof}
Let $\mathfrak e:0\to A\xrightarrow{i}E\xrightarrow{p}B\to0$
be a central extension.
If $\mathfrak e$ is universal, Theorem~\ref{thm:five-universal} shows
that $E$ and $B$ are perfect and $A\cong H_2^{\br}(B,\Z)$.
Thus $\mathfrak e$ is stem, and \eqref{eq:five-schur-duality}
makes it a Schur cover.
Conversely, if $B$ is perfect and $\mathfrak e$ is a Schur cover,
Proposition~\ref{prop:five-kernel-criterion} gives a surjection $\partial_{\mathfrak e}:H_2^{\br}(B,\Z)\longrightarrow A.$ Its source and target are finite of the same order by
\eqref{eq:five-schur-duality}, hence it is an isomorphism.
Proposition~\ref{prop:five-kernel-criterion} now gives universality.
\end{proof}

\section{Section pairs of Lie algebras}\label{sec:lie}

\subsection{Homology and cohomology}
Let $A=(\mathfrak d,\xi,\zeta)$ be a section pair of Lie $k$-algebras.
For the Chevalley--Eilenberg computations below, assume that
$\mathfrak d$ is projective over $k$. In particular, this holds when $k$
is a field.

The algebra $\Lambda_A=\mathcal U(\mathfrak d)\#k[L]$ is an augmented
$k$-algebra, with augmentation
\[
 \varepsilon_{\Lambda_A}:\Lambda_A\longrightarrow k,\qquad
 u\#\ell\longmapsto\varepsilon_{\mathcal U(\mathfrak d)}(u)
 \quad(\ell\in L),
\]
where $\varepsilon_{\mathcal U(\mathfrak d)}$ is the usual augmentation,
sending $1$ to $1$ and every $x\in\mathfrak d$ to $0$.

As in the group case we write
\[
H^n(A,M)=H^n(\mathcal{U}(A),M),
 \qquad
 H_n(A,N)=H_n(\mathcal{U}(A),N).
\]

The Chevalley--Eilenberg resolution of $\mathfrak d$ has terms
\[
 K_n(\mathfrak d)=\mathcal U(\mathfrak d)\otimes_k
                    \bigwedge^n_k\mathfrak d
\]
and differential
\begin{align*}
 \partial_n(u\otimes x_1\wedge\cdots\wedge x_n)
 ={}&\sum_{i=1}^n(-1)^{i+1}ux_i\otimes
          x_1\wedge\cdots\wedge\widehat{x_i}\wedge\cdots\wedge x_n\\
 &+\sum_{i<j}(-1)^{i+j}u\otimes[x_i,x_j]\wedge
       x_1\wedge\cdots\wedge\widehat{x_i}\wedge\cdots
                     \wedge\widehat{x_j}\wedge\cdots\wedge x_n.
\end{align*}
The hats in this formula indicate omitted entries. 
The operators $e$ and $f$ on $K_n(\mathfrak d)$ are defined by
\begin{align*}
 e(u\otimes x_1\wedge\cdots\wedge x_n)
 &=\mathcal U(\xi)(u)\otimes\xi(x_1)\wedge\cdots\wedge\xi(x_n),\\
 f(u\otimes x_1\wedge\cdots\wedge x_n)
 &=\mathcal U(\zeta)(u)\otimes\zeta(x_1)\wedge\cdots\wedge\zeta(x_n),
\end{align*}
for $u\in\mathcal U(\mathfrak d)$ and $x_1,\ldots,x_n\in\mathfrak d$.
 These operators
commute with $\partial_n$ because $\xi$ and $\zeta$ preserve brackets.
Hence $K_\bullet(\mathfrak d)\to k$ is a resolution of $k$ by left $\Lambda_A$-modules.

\begin{proposition}\label{lie:ce-comparison}
Let $M$ and $N$ be respectively a left and a right $A$-module.
\begin{enumerate}
\item If $M=eM+fM$, then
$
 H^n(A,M)\cong
 H^n\operatorname{Hom}_{\Lambda_A}(K_\bullet(\mathfrak d),M).
$
\item If the map
\[
 \mu_N:N(1-e)\longrightarrow Ne,
 \qquad n\longmapsto n(f-e)
\]
is injective, then
$
 H_n(A,N)\cong
 H_n\bigl(N\otimes_{\Lambda_A}K_\bullet(\mathfrak d)\bigr).
$
\end{enumerate}
These identifications are natural in the coefficients.
\end{proposition}

\begin{proof}
Since $\mathfrak d$ is projective over $k$, the augmented
Chevalley--Eilenberg complex is exact
\cite[Lemma~4.1]{Rinehart1963}.
Each $\bigwedge^n_k\mathfrak d$ is projective over $k$ and
$K_n(\mathfrak d)=\mathcal U(\mathfrak d)\otimes_k\bigwedge^n_k\mathfrak d$
has the induced $\Lambda_A$-module structure.
Theorem~\ref{thm:ip-bar-resolution} therefore proves both assertions.
\end{proof}

Explicitly, the cochain group in degree $n$ is
\begin{equation}\label{lie:compatible-cochains}
 C^n(A,M)=\left\{c\in\operatorname{Hom}_k(\bigwedge^n_k\mathfrak d,M):
 \ c\bigwedge^n\xi=ec,\quad
 c\bigwedge^n\zeta=fc\right\}.
\end{equation}
For cochains on an exterior power we use the notation
$c(x_1,\ldots,x_n)=c(x_1\wedge\cdots\wedge x_n)$.
For a cochain $g$ on a tensor product of exterior powers, we
separate the two blocks of arguments by a semicolon. With
$\mathbf x=(x_1,\ldots,x_p)$ and $\mathbf a=(a_1,\ldots,a_{n-p})$, we write
\[
\begin{aligned}
 g(\mathbf x\,;\,\mathbf a)
 &=g(x_1,\ldots,x_p\,;\,a_1,\ldots,a_{n-p})\\
 &=g\bigl((x_1\wedge\cdots\wedge x_p)
       \otimes(a_1\wedge\cdots\wedge a_{n-p})\bigr).
\end{aligned}
\]
The differential on $C^n(A,M)$ is the ordinary Chevalley--Eilenberg differential
\begin{align*}
 (dc)(x_1,\ldots,x_{n+1})
 ={}&\sum_{i=1}^{n+1}(-1)^{i+1}x_i\cdot
             c(x_1,\ldots,\widehat{x_i},\ldots,x_{n+1})\\
 &+\sum_{i<j}(-1)^{i+j}
 c([x_i,x_j],x_1,\ldots,\widehat{x_i},\ldots,
                             \widehat{x_j},\ldots,x_{n+1}).
\end{align*}
The compatibility conditions are preserved by this differential.
\subsection{Comparison with post-Lie homology and cohomology}
Let $k$ be a field of characteristic zero and let
$(\mathfrak a,[-,-],\triangleright)$ be a post-Lie algebra. As in
Proposition~\ref{tf:post-equivalence}, write
$\mathfrak d=\mathfrak a\rtimes_{\ell}\mathfrak a_\circ$ and
$A=(\mathfrak d,\xi,\zeta)$, where $\xi(a,x)=(0,x)$ and
$\zeta(a,x)=(x,x)$. The inclusions of the two summands are given by
$i(a)=(a,0)$ and $j(x)=(0,x)$.

Vallette's operadic chain complex~\cite[Appendix, \S3.2]{VallettePostLieHomology}
has degree-$m$ term
\[
 C_m^{\mathrm{PostLie}}(\mathfrak a)
 =
 \bigoplus_{\substack{p+q=m\\q\geq1}}
 \bigwedge^q\mathfrak a\otimes\bigwedge^p\mathfrak a_\circ .
\]
For $\tau=t_1\wedge\cdots\wedge t_m$, write $\tau_{\widehat{i_1},\ldots,\widehat{i_n}}$ for the wedge obtained by omitting $t_{i_1},\ldots,t_{i_n}$.
Write $\partial_{\mathfrak a}$ and $\partial_{\mathfrak a_\circ}$ for the Chevalley--Eilenberg
differentials with trivial coefficients. For $\alpha=a_1\wedge\cdots\wedge a_q$ and $\beta=x_1\wedge\cdots\wedge x_p$,
Vallette's right product $a\circ x=-x\triangleright a$ gives
\begin{equation}\label{lie:vallette-differential}
\begin{aligned}
 \partial(\alpha\otimes\beta)
 &= (\partial_{\mathfrak a}\alpha)\otimes\beta
    +(-1)^q\alpha\otimes\partial_{\mathfrak a_\circ}\beta\\
 &\quad+\sum_{r=1}^{q}\sum_{s=1}^{p}(-1)^{r+s-1}
   \bigl(\alpha_{\widehat r}\wedge(a_r\circ x_s)\bigr)
   \otimes\beta_{\widehat s}.
\end{aligned}
\end{equation}

We write $H_m^{\mathrm{PostLie}}(\mathfrak a)
 =H_m(C_\bullet^{\mathrm{PostLie}}(\mathfrak a))$ for its degree-$m$ homology.

\begin{proposition}\label{lie:vallette-homology}
Let $W_k$ be the cobrace module of Definition~\ref{rem:brace-cobrace-modules} with trivial $\mathfrak d$-action.
The complex $W_k\otimes_{\Lambda_A}K_\bullet(\mathfrak d)$ is isomorphic to $C_\bullet^{\mathrm{PostLie}}(\mathfrak a)$.
Therefore $H_m(A,W_k)\cong H_m^{\mathrm{PostLie}}(\mathfrak a)$ for $m\geq0$.
\end{proposition}
\begin{proof}
By Remark~\ref{rem:ip-bar-resolution}, Proposition~\ref{lie:ce-comparison} applies to $W_k$.
As a right $k[L]$-module, $W_k\cong(1-e)k[L]$ via
$(1,0)\mapsto 1-e$ and $(0,1)\mapsto f-e$. Since $\mathfrak d$ acts trivially on
$W_k$, $\mathcal U(\mathfrak d)$ acts through its augmentation. Thus
$t\otimes(u\otimes w)\mapsto\varepsilon(u)t\otimes w$ identifies  $W_k\otimes_{\Lambda_A}K_m(\mathfrak d)$ with
\[
 W_k\otimes_{k[L]}\bigwedge^m\mathfrak d
 \ \cong\ \frac{\bigwedge^m\mathfrak d}{\bigwedge^m(\xi(\mathfrak d))}.
\]
This isomorphism sends $(1-e)\otimes v$ to the class of $v$, since
$e$ acts on $\bigwedge^m\mathfrak d$ by $\bigwedge^m\xi$.
Exterior product for $\mathfrak d=i(\mathfrak a)\oplus j(\mathfrak a_\circ)$
identifies $\bigwedge^m\mathfrak d$ with
$\bigoplus_{\substack{p+q=m}}
      \bigwedge^q\mathfrak a\otimes\bigwedge^p\mathfrak a_\circ $.
Since $\xi(\mathfrak d)=j(\mathfrak a_\circ)$, the summand with $q=0$ is
precisely $\bigwedge^m(\xi(\mathfrak d))$. Passing to the quotient gives
\begin{equation}\label{lie:vallette-quotient}
 \frac{\bigwedge^m\mathfrak d}{\bigwedge^m(\xi(\mathfrak d))}
 \ \cong\ \bigoplus_{\substack{p+q=m\\q\geq1}}
      \bigwedge^q\mathfrak a\otimes\bigwedge^p\mathfrak a_\circ .
\end{equation}

The Chevalley--Eilenberg differential descends to this quotient because
$\xi(\mathfrak d)$ is a Lie subalgebra. With trivial coefficients it is given by
\[
 \partial_{\mathfrak d}(z_1\wedge\cdots\wedge z_m)
 =
 \sum_{1\leq u<v\leq m}(-1)^{u+v}[z_u,z_v]_{\mathfrak d}
 \wedge z_1\wedge\cdots\wedge\widehat z_u\wedge\cdots
 \wedge\widehat z_v\wedge\cdots\wedge z_m.
\]

Write $I=\bigwedge^\bullet i$ and $J=\bigwedge^\bullet j$.
For $p+q=m$ with $p\geq0$ and $q\geq1$, let
$\alpha=a_1\wedge\cdots\wedge a_q\in\bigwedge^q\mathfrak a$ and
$\beta=x_1\wedge\cdots\wedge x_p\in\bigwedge^p\mathfrak a_\circ$.
The inverse of~\eqref{lie:vallette-quotient} sends $\alpha\otimes\beta$ to the class of
\[
 I(\alpha)\wedge J(\beta)
 =i(a_1)\wedge\cdots\wedge i(a_q)\wedge j(x_1)\wedge\cdots\wedge j(x_p).
\]
Applying
$\partial_{\mathfrak d}$ to this representative gives
\[
\begin{aligned}
 &\partial_{\mathfrak d}\bigl(I(\alpha)\wedge J(\beta)\bigr)\\
 &\quad=\sum_{1\leq r<s\leq q}(-1)^{r+s}
   [i(a_r),i(a_s)]\wedge I(\alpha_{\widehat r,\widehat s})\wedge J(\beta)\\
 &\qquad+\sum_{1\leq s<t\leq p}(-1)^{(q+s)+(q+t)}
   [j(x_s),j(x_t)]\wedge I(\alpha)\wedge J(\beta_{\widehat s,\widehat t})\\
 &\qquad+\sum_{r=1}^{q}\sum_{s=1}^{p}(-1)^{r+(q+s)}
   [i(a_r),j(x_s)]\wedge I(\alpha_{\widehat r})\wedge J(\beta_{\widehat s})\\[2pt]
 &\quad=I(\partial_{\mathfrak a}\alpha)\wedge J(\beta)
   +(-1)^q I(\alpha)\wedge J(\partial_{\mathfrak a_\circ}\beta)\\
 &\qquad+\sum_{r=1}^{q}\sum_{s=1}^{p}(-1)^{r+s-1}
   I\bigl(\alpha_{\widehat r}\wedge(a_r\circ x_s)\bigr)
   \wedge J(\beta_{\widehat s}).
\end{aligned}
\]
For the second equality, use that $i$ and $j$ are Lie algebra maps,
$[i(a),j(x)]=-i(x\triangleright a)=i(a\circ x)$.
Applying the isomorphism~\GPTadd{\eqref{lie:vallette-quotient}}
$[I(\gamma)\wedge J(\eta)]\mapsto\gamma\otimes\eta$ to the last two lines
gives~\eqref{lie:vallette-differential}.
\end{proof}

The cochain complex of Lazarev, Sheng and Tang
\cite[Definition~3.1 and formula~(26)]{LazarevShengTangPostLie}
has $C^0_{\mathrm{PostLie}}(\mathfrak a)=0$ and, for $m\geq1$,
\[
 C^m_{\mathrm{PostLie}}(\mathfrak a)
 =
 \bigoplus_{p=0}^{m-1}
 \operatorname{Hom}_k\!\left(
 \bigwedge^p\mathfrak a_\circ\otimes\bigwedge^{m-p}\mathfrak a,
 \mathfrak a\right).
\]

Write $u=(u_p)_{0\leq p<m}$. For $0\leq p<m$, the Chevalley--Eilenberg differential
in the $\mathfrak a_\circ$-variables is
\[
\begin{aligned}
 &(d_{\mathfrak a_\circ}u_p)(\mathbf x\,;\,\mathbf a)\\
 &\quad=\sum_{s=1}^{p+1}(-1)^{s+1}
   \Bigl(x_s\triangleright u_p(\mathbf x_{\widehat s}\,;\,\mathbf a)
\\[-2pt]
 &\qquad\qquad
   -\sum_{r=1}^{m-p}
    u_p(\mathbf x_{\widehat s}\,;\,
        a_1,\ldots,x_s\triangleright a_r,\ldots,a_{m-p})\Bigr)\\
 &\qquad+\sum_{1\leq s<t\leq p+1}(-1)^{s+t}
   u_p(\{x_s,x_t\},\mathbf x_{\widehat s,\widehat t}\,;\,\mathbf a),
\end{aligned}
\]
where $\mathbf x=(x_1,\ldots,x_{p+1})$ and
$\mathbf a=(a_1,\ldots,a_{m-p})$.

In the $\mathfrak a$-variables, the adjoint Chevalley--Eilenberg
differential is
\[
\begin{aligned}
 &(d_{\mathfrak a}u_p)(\mathbf x\,;\,\mathbf a)\\
 &\quad=\sum_{r=1}^{m-p+1}(-1)^{r+1}
   [a_r,u_p(\mathbf x\,;\,\mathbf a_{\widehat r})]\\
 &\qquad+\sum_{1\leq r<t\leq m-p+1}(-1)^{r+t}
   u_p(\mathbf x\,;\,[a_r,a_t],\mathbf a_{\widehat r,\widehat t}),
\end{aligned}
\]
where $\mathbf x=(x_1,\ldots,x_p)$ and
$\mathbf a=(a_1,\ldots,a_{m-p+1})$.

In degree $m$, we write $d$ for the cochain differential
$\partial=(-1)^{m-1}d_\pi$ of~\cite[Eq.~(26)]{LazarevShengTangPostLie}.
The degree-$(m+1)$ cochain $du$ has components
\[
\begin{aligned}
 (du)_0&=d_{\mathfrak a}u_0,\\
 (du)_p&=d_{\mathfrak a_\circ}u_{p-1}+(-1)^p d_{\mathfrak a}u_p
          &&(1\leq p<m),\\
 (du)_m&=d_{\mathfrak a_\circ}u_{m-1}+S(u).
\end{aligned}
\]
The shuffle $S(u)$ is given by
\begin{equation}\label{lie:lst-shuffle}
\begin{aligned}
 S(u)(x_1,\ldots,x_m\,;\,a)
 &=(-1)^{m-1}
   \sum_{p=0}^{m-1}\ \sum_{\sigma\in\operatorname{Sh}(p,m-p)}
   \operatorname{sgn}(\sigma)\\
 &\quad{}\cdot
   u_p(x_{\sigma(1)},\ldots,x_{\sigma(p)}\,;\,
       x_{\sigma(p+1)},\ldots,x_{\sigma(m)})\triangleright a .
\end{aligned}
\end{equation}
Here $\operatorname{Sh}(p,m-p)$ denotes the set of $(p,m-p)$-shuffles.
The shuffle formula uses the common underlying vector space of
$\mathfrak a_\circ$ and $\mathfrak a$.

We write $H^m_{\mathrm{PostLie}}(\mathfrak a)
 =H^m(C^\bullet_{\mathrm{PostLie}}(\mathfrak a))$ for its degree-$m$ cohomology.

\begin{proposition}\label{lie:lst-cohomology}
With the adjoint action, $\mathfrak d$ is a brace $A$-module. The complex computing
$H^\bullet(A,\mathfrak d)$ is isomorphic to
$C^\bullet_{\mathrm{PostLie}}(\mathfrak a)$.
In particular, $H^m(A,\mathfrak d)\cong H^m_{\mathrm{PostLie}}(\mathfrak a)$
for $m\geq0$.
\end{proposition}
\begin{proof}
By Remark~\ref{rem:ip-bar-resolution} and Proposition~\ref{lie:ce-comparison}, we may use the cochains
of~\eqref{lie:compatible-cochains}. In degree zero, \eqref{lie:compatible-cochains} gives
$C^0(A,\mathfrak d)=\operatorname{im}\xi\cap\operatorname{im}\zeta=0$.
For such a cochain
$F:\bigwedge^m\mathfrak d\to\mathfrak d$, write $F=(u,v)$ for its
two coordinates. The identity $F\circ\bigwedge^m\xi=\xi\circ F$ implies
that $u$ vanishes on $\bigwedge^m(\xi(\mathfrak d))$.
For $w=(a_1,x_1)\wedge\cdots\wedge(a_m,x_m)$, the identity
$F\circ\bigwedge^m\zeta=\zeta\circ F$ gives
\[
 F\bigl((\bigwedge^m\zeta)(w)\bigr)=(v(w),v(w)).
\]
Taking first coordinates yields $v=u\circ\bigwedge^m\zeta$.
Conversely, let $u:\bigwedge^m\mathfrak d\to\mathfrak a$ be $k$-linear
and vanish on $\bigwedge^m(\xi(\mathfrak d))$. Then
$F=(u,u\circ\bigwedge^m\zeta)$ is a cochain, using
$\zeta\xi=\zeta^2=\zeta$.

Define $\Phi_m(F)=(u_0,\ldots,u_{m-1})$, where
\[
 u_p(x_1,\ldots,x_p\,;\,a_1,\ldots,a_{m-p})
 =
 u\bigl(j(x_1)\wedge\cdots\wedge j(x_p)\wedge
          i(a_1)\wedge\cdots\wedge i(a_{m-p})\bigr).
\]
To construct the inverse, start with a tuple $(u_0,\ldots,u_{m-1})$ with $u_p\in \Hom(\bigwedge^p\mathfrak a_\circ\otimes\bigwedge^{m-p}\mathfrak a,\mathfrak a)$ for
each $p<m$. Then, extend it to a map $u\colon \wedge^m\mathfrak d\to \mathfrak a$ through the identification $\wedge^m\mathfrak d \cong \bigoplus_{p=0}^m(\bigwedge^p\mathfrak a_\circ\otimes\bigwedge^{m-p}\mathfrak a)$ such that it is zero on $\bigwedge^m(\xi(\mathfrak d))$.
 Then the inverse maps $\Phi_m^{-1}(u_0,\dots,u_{m-1})=(u,u\circ\bigwedge^m\zeta)$.

Let $\delta$ denote the Chevalley--Eilenberg differential of
$\mathfrak d$ with coefficients in its adjoint representation.
To compute the $p$-th component of $\Phi_{m+1}(\delta F)$ for
$0\leq p\leq m$, we evaluate the first coordinate of $\delta F$ on the element
\[w=j(x_1)\wedge\cdots\wedge j(x_p)\wedge
      i(a_1)\wedge\cdots\wedge i(a_{m-p+1}).\]
We have,
\begin{equation}\label{lie:lst-ce-evaluation}
\begin{aligned}
 (\delta F)(w)
 &=\sum_{s=1}^{p}(-1)^{s+1}
       [j(x_s),F(w_{\widehat s})]
   +\sum_{r=1}^{m-p+1}(-1)^{p+r+1}
       [i(a_r),F(w_{\widehat{p+r}})]\\
 &\quad+\sum_{1\leq s<t\leq p}(-1)^{s+t}
       F\bigl([j(x_s),j(x_t)]\wedge w_{\widehat s,\widehat t}\bigr)\\
 &\quad+\sum_{s=1}^{p}\sum_{r=1}^{m-p+1}(-1)^{s+p+r}
       F\bigl([j(x_s),i(a_r)]\wedge w_{\widehat s,\widehat{p+r}}\bigr)\\
 &\quad+\sum_{1\leq r<t\leq m-p+1}(-1)^{(p+r)+(p+t)}
       F\bigl([i(a_r),i(a_t)]\wedge w_{\widehat{p+r},\widehat{p+t}}\bigr).
\end{aligned}
\end{equation}
 Let $ \mathbf x=(x_1,\ldots,x_p)$ and
 $\mathbf a=(a_1,\ldots,a_{m-p+1})$. We have
\begin{equation}
 \label{eq:brack}[i(a_r),F(w_{\widehat{p+r}})]=\bigl([a_r,u(w_{\widehat{p+r}})]-v(w_{\widehat{p+r}})\triangleright a_r,0\bigr).
\end{equation}
Since $v=u\circ\bigwedge^m\zeta$ and
$\zeta i=0$, the term $-v(w_{\widehat{p+r}})\triangleright a_r$ vanishes whenever any $i$-entry remains in
$w_{\widehat{p+r}}$. Then for $p<m$, the second and last sum of~\eqref{lie:lst-ce-evaluation} yield
\[
\begin{aligned}
 &\sum_{r=1}^{m-p+1}(-1)^{p+r+1}
   [a_r,u_p(\mathbf x\,;\,\mathbf a_{\widehat r})]\\
 &\quad+\sum_{1\leq r<t\leq m-p+1}(-1)^{p+r+t}
   u_p(\mathbf x\,;\,[a_r,a_t],\mathbf a_{\widehat r,\widehat t})\\
 &\quad=(-1)^p(d_{\mathfrak a}u_p)(\mathbf x\,;\,\mathbf a).
\end{aligned}
\] For $p=m$ there is only one
$i$-entry in $w$, and removing it leaves a wedge on which $u$ vanishes. Thus, the last sum is zero and the only contributing element of~\eqref{eq:brack} is $-v(w_{\widehat{p+r}})\triangleright a_r$ which is
\[
 -
 u\bigl((j(x_1)+i(x_1))\wedge\cdots\wedge
             (j(x_m)+i(x_m))\bigr)\triangleright a,
\]
using $\zeta j(x)=j(x)+i(x)$.
 The
all-$j$ term vanishes, so the second sum is
\[
\begin{aligned}
 &(-1)^{m-1}\sum_{\ell=0}^{m-1}
    \sum_{\sigma\in\operatorname{Sh}(\ell,m-\ell)}
    \operatorname{sgn}(\sigma)\\
 &\qquad{}\cdot
    u_\ell(x_{\sigma(1)},\ldots,x_{\sigma(\ell)}\,;\,
            x_{\sigma(\ell+1)},\ldots,x_{\sigma(m)})
          \triangleright a
 =S(u)(x_1,\ldots,x_m\,;\,a).
\end{aligned}
\]
This is~\eqref{lie:lst-shuffle}.

For $p=0$ the three remaining sums vanish and for $p\geq1$ since 
\[[j(x_s),F(z)]=\bigl(x_s\triangleright u(z),\{x_s,v(z)\}\bigr),\]
 they give
\[
\begin{aligned}
 &\sum_{s=1}^{p}(-1)^{s+1}x_s\triangleright
       u_{p-1}(\mathbf x_{\widehat s}\,;\,\mathbf a)\\
 &\quad+\sum_{1\leq s<t\leq p}(-1)^{s+t}
   u_{p-1}(\{x_s,x_t\},\mathbf x_{\widehat s,\widehat t}\,;\,\mathbf a)\\
 &\quad+\sum_{s=1}^{p}\sum_{r=1}^{m-p+1}(-1)^s
   u_{p-1}\bigl(\mathbf x_{\widehat s}\,;\,
      a_1,\ldots,x_s\triangleright a_r,\ldots,a_{m-p+1}\bigr)\\
 &\quad=(d_{\mathfrak a_\circ}u_{p-1})(\mathbf x\,;\,\mathbf a).
\end{aligned}
\]
This concludes the proof.
\end{proof}

\subsection*{Acknowledgements}
        The author is supported by FNRS under the ASP Grant No. 40017081. 
        
This work started in November 2025, the original idea and structure of the paper were found at that moment. Since July 2026, I have used successive versions of ChatGPT (5.6 sol, 6 Astra, 6.1 sol, 6.2 Astra) to complete the paper. It has been used to search the literature, generate proofs, explore directions and review the paper. ChatGPT realised that the category of modules introduced in the paper over a section pair is equivalent to the category of modules over the smash product algebra $\Lambda_S$. I would qualify this as its main contribution since it greatly modified the presentation of the paper and unlocked some results I was stuck on at the time. Many proofs were generated by ChatGPT and then proofread and rewritten by me.

\bibliographystyle{abbrv}
\bibliography{ref}
\end{document}